\documentclass[11pt,a4paper]{amsart}
\usepackage[T1]{fontenc}
\usepackage{lmodern,amsmath,amssymb,mathtools}
\usepackage[hmargin=34mm,vmargin=31mm,headheight=14pt]{geometry}
\usepackage{microtype}
\usepackage[hidelinks,pdfencoding=auto]{hyperref}
\hypersetup{pdftitle={Regularity jumps and the normalization of Rees algebras of monomial ideals},pdfauthor={Le Xuan Dung and Truong Thi Hien}}

\newtheorem{theorem}{Theorem}[section]
\newtheorem{proposition}[theorem]{Proposition}
\newtheorem{lemma}[theorem]{Lemma}
\newtheorem{corollary}[theorem]{Corollary}
\theoremstyle{definition}
\newtheorem{example}[theorem]{Example}
\newtheorem*{remark}{Remark}
\newtheorem*{question}{Question}
\theoremstyle{plain}
\newtheorem{mainthm}{Theorem}

\numberwithin{equation}{section}
\DeclareMathOperator{\reg}{reg}
\DeclareMathOperator{\Tor}{Tor}
\DeclareMathOperator{\conv}{conv}
\DeclareMathOperator{\Sq}{Sq}
\newcommand{\hz}{\mathcal H}
\newcommand{\hyp}{\mathcal P}
\newcommand{\ZZ}{\mathbb Z}
\newcommand{\RR}{\mathbb R}
\newcommand{\FF}{\mathbb F}
\newcommand{\m}{\mathfrak m}
\newcommand{\n}{\mathfrak n}
\newcommand{\dmax}{d_{\max}}
\newcommand{\cl}[1]{\overline{#1}}
\newcommand{\ind}{\mathbf 1}
\newcommand{\ints}[2]{[#1,#2]_{\ZZ}}
\newcommand{\fourideal}{\mathfrak a}
\allowdisplaybreaks[2]
\title[Regularity jumps and normalization]{Regularity jumps and the normalization\\ of Rees algebras of monomial ideals}
\author{Le Xuan Dung}
\address{Hong Duc University, 565 Quang Trung, Hac Thanh, Thanh Hoa, Vietnam}
\email{\href{mailto:lexuandung@hdu.edu.vn}{lexuandung@hdu.edu.vn}}

\author{Truong Thi Hien}
\address{University of Information Technology,\newline
  Vietnam National University Ho Chi Minh City, Vietnam}
\email{\href{mailto:hientt@uit.edu.vn}{hientt@uit.edu.vn}
}
\date{}

\begin{document}

\begin{abstract}
For Conca's squarefree cubic ideal $J_T$, $T\ge2$, we prove that
$\reg J_T^s=3s+(T-1)\ind_{\{s\ge T\}}$ and $\reg\cl{J_T^s}=3s$
for all $s\ge1$. This settles his conjecture on the first nonlinear
power. More generally, we study two families of monomial ideals
$I\subseteq k[x,y,Z]$ defined by labeled bipartite graphs on $Z$.
For each induced cycle $C$, let $c(C)$ count the integers strictly
between the weights of its two perfect matchings. The regularity
defect of $I^s$ is the largest $c(C)$ for $|C|\le2s$, or zero if
there is no such cycle. The sum of $c(C)$ over induced $2r$-cycles
counts the minimal monomial $\mathcal R(I)$-module generators of
$\cl{\mathcal R(I)}$ in degree $r\ge2$.

Given the generating degree of $I$, the ordered pair $(x,y)$ and $Z$,
we recover these generators from the convex hull of certain nonlinear
Betti multidegrees of a single sufficiently high power of $I$.
Even the standard graded Betti tables of all powers need not determine them.
In four variables we prescribe the position and size of the first jump
independently. We also compute the regularity of all powers of two
other ideals of Conca.
\end{abstract}

\maketitle

\section*{Introduction}

Let $S$ be a standard graded polynomial ring over a field $k$ and
$I\subset S$ a nonzero proper ideal generated by forms of degree $d$.
Suppose $I^s$ has a linear resolution for $1\le s<T$. How far
can $I^T$ be from having a linear resolution? We measure this by the
\emph{regularity defect} $f_I(s)=\reg I^s-ds$. This function is
eventually constant \cite{CHT,Kod}, and $f_I(s)=0$ precisely when
$I^s$ has a linear resolution.

For quadratic monomial ideals, Herzog, Hibi and Zheng
\cite[Theorem~3.2]{HHZ} proved that $f_I(1)=0$ forces $f_I(s)=0$
for all $s$. In degree three, Sturmfels \cite{St} gave a squarefree
ideal with a linear resolution whose square has a nonlinear first
syzygy. The question is how late the first nonlinear power can occur.

Conca \cite[Hint~5.2]{Conca} proposed the following generalization of
Sturmfels' example. For $T\ge2$ let $Z=\{z_1,\ldots,z_{2T}\}$, set
$z_{2T+1}=z_1$ and $E_i=z_i z_{i+1}$. Denote by $\Sq_3(Z)$ the
ideal generated by the squarefree cubics in $Z$ and set
\[
 J_T=(xE_i\mid i\text{ odd})+(yE_i\mid i\text{ even})+\Sq_3(Z)
       \ \subseteq\ k[x,y,Z].
\]
For $T=2$ this is Sturmfels' ideal. Conca conjectured that $J_T^T$
is the first nonlinear power. We settle this conjecture and at the
same time treat the ideal $K_T$ obtained by replacing $\Sq_3(Z)$
by $(Z)^3$. Write $\cl B$ for the integral closure of an ideal $B$.

\begin{mainthm}\label{thm:conca}
Let $T\ge2$ and let $I$ be either $J_T$ or $K_T$. For all $s\ge1$,
\[
 \reg I^s=3s+(T-1)\ind_{\{s\ge T\}},\qquad
 \reg\cl{I^s}=3s.
\]
The power $I^s$ is integrally closed if and only if $s<T$.
\end{mainthm}

The two perfect matchings of the cycle account for both the jump in
regularity and the new monomials in the integral closure at $s=T$.
Let $u=z_1\cdots z_{2T}$. Consider a product of $T$ minimal generators of $J_T$
dividing $x^Ty^Tu$. A factor from $\Sq_3(Z)$ would raise the $Z$-degree
above $2T$. Thus each factor is $xE_i$ or $yE_i$, and the edges form
a perfect matching since $u$ is squarefree. The only such products are
$x^Tu$ and $y^Tu$. They give a minimal first syzygy of degree $4T$, so
\[
                 f_{J_T}(T)\ge 4T-1-3T=T-1.
\]
The intermediate $x$-exponents give the missing monomials. For $0<j<T$,
\[
 (x^jy^{T-j}u)^T=(x^Tu)^j(y^Tu)^{T-j}\in(J_T^T)^T,
 \qquad x^jy^{T-j}u\in\cl{J_T^T}\setminus J_T^T.
\]
These $T-1$ monomials generate $\cl{J_T^T}$ modulo $J_T^T$
(Theorem~\ref{thm:normalization}).

Chau, Hang and Vu \cite[Theorems~1.2 and~1.4]{CHV} constructed two
families of cover ideals of Cohen--Macaulay graphs. In the first,
the defect can be arbitrarily large uniformly for $s\ge2$. In the
second, the ideals are generated in degree $2T+1$ and their powers
have linear quotients for $s<T$. For $s\ge T$, the two perfect matchings
of a $2T$-cycle in the complement graph give a minimal first syzygy of
degree $s(2T+1)+2$ \cite[proof of Proposition~4.8]{CHV}. For $J_T^s$
the corresponding degree is $3s+T$. The proof of
Theorem~\ref{thm:conca} shows that this syzygy accounts for the entire
defect for $s\ge T$ and that the defect vanishes for $s<T$.

For the upper bound we group the generators by their $Z$-part.
Within each group, gaps between successive $x$-exponents control
the degrees of the syzygies. The argument applies to any simple bipartite graph $G$
on $Z=\{z_1,\ldots,z_n\}$, $n\ge3$. Fix an integer $D\ge1$ and
integer edge labels $0\le h_e\le D$. In $S=k[x,y,Z]$ let
$A=(x^{h_e}y^{D-h_e}z_i z_j\mid e=\{i,j\}\in E(G))$. The ideals
\[
 J=A+(x,y)^{D-1}\Sq_3(Z),\qquad K=A+(Z)^3(x,y,Z)^{D-1}
\]
are generated in degree $d=D+2$.

The weight of a matching is the sum of its edge labels. For an
induced cycle $C$ of length $2r_C$, let $a_C\le b_C$ be the weights
of its two perfect matchings. Set $\Delta(C)=b_C-a_C$ and
$c(C)=\max\{0,\Delta(C)-1\}$.

For $I=J$ or $K$, write $\mathcal R(I)=S[IU]$ and let $m_I(r)$ count
the minimal monomial $\mathcal R(I)$-module generators of
$\cl{\mathcal R(I)}$ in $U$-degree $r$. We call $\reg\cl{I^s}-ds$
the \emph{normal defect}. The next result combines
Theorems~\ref{thm:graph} and~\ref{thm:normalization}.

\begin{mainthm}\label{thm:intrograph}
Let $I=J$ or $K$. For $s\ge1$ and $r\ge2$,
\[
 f_I(s)=\max\bigl(\{0\}\cup\{c(C):r_C\le s\}\bigr),\qquad
 m_I(r)=\sum_{r_C=r}c(C),
\]
where $C$ runs over the induced cycles of $G$. Moreover,
$\reg\cl{I^s}=ds$ for every $s\ge1$.
\end{mainthm}

The maximum and the sum in Theorem~\ref{thm:intrograph} come from
the same gaps. Each gap gives a first syzygy, and each intervening
integer gives a missing monomial. To see why even intersecting cycles
contribute separately, we represent products of edge factors by
integral flows. Along the paths of Lemma~\ref{le:gaps}, only a change
of matching on an induced cycle can cross a gap. At the first crossing,
dividing the missing monomial by the factors common to the two
products leaves a monomial from that cycle alone.

For fixed $d$, Theorem~\ref{thm:profiles} characterizes the pairs
$(f_I,m_I)$ that occur in these families. As $d$ varies, every
nondecreasing, eventually constant integer sequence $f$ with $f(1)=0$
occurs as $f_I$ with $\dim S/I=2$ (Corollary~\ref{co:class}).
For such sequences this settles the conjecture of Hoa, Nguyen and
Trung \cite[after Example~3.6]{HNT} in positive dimension.

Theorem~\ref{thm:intrograph} tells us how many new module generators
occur in each $U$-degree. Can we recover the generators themselves
from the syzygies of a single power? Even the standard graded Betti
tables of all powers need not determine them (Example~\ref{ex:alltables}).
In the fine grading, every nonlinear Betti multidegree of $I^s$ in
homological degree $i$ has $Z$-degree at least $2s+i-1$
(Theorem~\ref{thm:betti}). We need only the multidegrees attaining
this bound (Theorem~\ref{thm:recover}).

\begin{mainthm}\label{thm:introrecover}
Let $I=J$ or $K$, $s\ge1$ and $1\le i\le n+1$. In coordinates
$(x,y,Z)$, let $\Pi_i$ be the convex hull of the multidegrees
$\alpha$ for which
\[
 \beta_{i,\alpha}(I^s)>0,\qquad |\alpha|>ds+i,\qquad
 |\alpha_Z|=2s+i-1.
\]
Given $d$, the ordered pair $(x,y)$ and the vertex variables $Z$,
$\Pi_i$ determines the minimal monomial $\mathcal R(I)$-module
generators of $\cl{\mathcal R(I)}$ through $U$-degree $s$, and hence
all of them if $s\ge\lfloor n/2\rfloor$. This bound is sharp for
$n\ge4$ and $d\ge3$, even for connected graphs.
\end{mainthm}

We recover $\Pi_1$ from $\Pi_i$ and identify the contributing cycles
by the minimal vertex supports of its nonempty coordinate faces.
The arithmetic mean of the vertices of each such face determines
the two matching weights. Two labelings of a $2\lfloor n/2\rfloor$-cycle, with a leaf
attached for odd $n$, show sharpness.

Theorem~\ref{thm:betti} also applies when we adjoin to $I^s$ any
subset of the minimal monomial generators of $\cl{I^s}$. In particular,
we determine all nonlinear graded Betti numbers of $J_T^s$ and $K_T^s$
(Corollary~\ref{cor:conca-betti}).

By Theorem~\ref{thm:intrograph}, a first jump at $r$ for $J$ or $K$
requires an induced $2r$-cycle and hence at least $2r+2$ variables.
For any $r\ge2$, Conca \cite[Theorem~4.1]{Conca} constructed an ideal
in four variables with its first jump at $r$. Can we also prescribe its size?
In Section~\ref{sec:four} we adapt Conca's four-variable construction to obtain
$f_{\fourideal}(s)=M\ind_{\{s\ge r\}}$ for any $M\ge1$. Four variables
are necessary (Corollary~\ref{cor:jump}).
For Conca's original ideal, Proposition~\ref{prop:four} confirms
the formula with $M=r-1$ suggested in \cite[end of Section~4]{Conca}.
It remains valid after deleting $z^{r+1}$ and $w^{r+1}$ as in
\cite[Hint~5.1]{Conca} (Proposition~\ref{prop:hint51}).

What does the first jump tell us about the normalization?
For $J$ and $K$, a first jump at $r$ forces a new module generator
in $U$-degree $r$ (Theorem~\ref{thm:intrograph}). For $\fourideal$,
all minimal module generators have $U$-degree at most two, however
large $r$ is (Proposition~\ref{prop:four-bound}). Conca's original
ideal and $J_r$, for instance, have the same defect sequence and
each needs $r-1$ additional module generators, all in $U$-degree
one for Conca's ideal and in $U$-degree $r$ for $J_r$.

\section{Preliminaries}\label{sec:prelim}

Let $S=k[X]$ be a standard graded polynomial ring over a field $k$.
For a nonzero finitely generated graded $S$-module $M$ we write
\[
 \beta_{i,j}(M)=\dim_k\Tor_i^S(k,M)_j,\qquad
 \reg M=\max\{j-i:\beta_{i,j}(M)\ne0\}.
\]
For multigraded $M$ we write $\beta_{i,\alpha}(M)$ for the Betti
number in multidegree $\alpha$. When $M$ is generated in degree $d$,
we call a nonzero $\beta_{i,\alpha}(M)$ \emph{nonlinear} if $|\alpha|>d+i$.

For a nonzero proper monomial ideal $B\subset S$, let $G(B)$ be its
minimal set of monomial generators and $\dmax(B)$ their largest degree.
Fix an order on $G(B)$. For $g\in G(B)$ let $B_{<g}$ be the ideal
generated by the monomials preceding $g$. The exact sequence
\begin{equation}\label{eq:colon}
 0\longrightarrow B_{<g}\longrightarrow B_{<g}+(g)\longrightarrow
 \big(S/(B_{<g}:g)\big)(-\deg g)\longrightarrow0
\end{equation}
gives
\[
 \reg(B_{<g}+(g))\le
 \max\{\reg B_{<g},\,\deg g+\reg S/(B_{<g}:g)\}
\]
for each $g$ after the first. If $B_{<g}:g$ is generated by variables
and a power $x^\ell$ of a further variable, then
$\reg S/(B_{<g}:g)=\ell-1$. If some order gives colons generated by
variables alone, $B$ has \emph{linear quotients} and
$\reg B=\dmax(B)$ by induction \cite[Chapter~8]{HH}.

Ordinary powers and their integral closures admit a common membership
test. Put $B_{s,\ZZ}=B^s$ and $B_{s,\RR}=\cl{B^s}$. For
$\FF\in\{\ZZ,\RR\}$ and $s\ge1$,
\begin{equation}\label{eq:newton}
 X^\alpha\in B_{s,\FF}
 \quad\Longleftrightarrow\quad
 \alpha\ge\sum_\gamma t_\gamma\gamma
 \quad\text{for some }t_\gamma\in\FF_{\ge0}
 \text{ with }\sum_\gamma t_\gamma=s,
\end{equation}
where $\gamma$ runs over the exponent vectors of $G(B)$ and $\ge$ is
coordinatewise. For $\FF=\RR$ this is the Newton polyhedron criterion
\cite[Proposition~1.4.6]{HS}. We call $B$ \emph{normal} if
$B^s=\cl{B^s}$ for all $s\ge1$. Since $S$ is normal,
the normalization of the Rees algebra $\mathcal R(B)=S[BU]$ is
$\cl{\mathcal R(B)}=\bigoplus_{s\ge0}\cl{B^s}U^s$
\cite[Proposition~5.2.4]{HS}. We write $\ints{a}{b}=[a,b]\cap\ZZ$ and
use $\ind$ for the indicator function.

\subsection*{Ideals of labeled bipartite graphs}
Let $G,J,K$ be as in the introduction, with $n\ge3$ and
$h_e\in\ints{0}{D}$ for each edge $e$. Identify $z_i$ with $i$
and put $\n=(Z)$ and $\m=(x,y)+\n$ in $S=k[x,y,Z]$. Recall that
\[
 \begin{aligned}
 A&=(x^{h_e}y^{D-h_e}z_i z_j\mid e=\{i,j\}\in E(G)),\\
 J&=A+(x,y)^{D-1}\Sq_3(Z),\qquad K=A+\n^3\m^{D-1}.
 \end{aligned}
\]
Both ideals are generated in degree $d=D+2$. For $D=1$, $J$ is
squarefree. Since $\sqrt K=\n$, we have $\dim S/K=2$.

For a cycle $C$ with edges $e_1,\ldots,e_{2r}$ in cyclic order, the
\emph{discrepancy}
\[
 \Delta(C)=\left|\sum_{i=1}^{2r}(-1)^{i-1}h_{e_i}\right|
\]
is the absolute change in the $x$-exponent on switching perfect
matchings. Write $|C|=2r$ and call $C$ \emph{induced} if it has no
chord. For $s\ge1$, put
\[
 L_s=\max\big(\{1\}\cup\{\Delta(C): C\text{ induced in }G,\ |C|\le2s\}\big).
\]

Fix $s\ge1$ and $I=J$ or $K$. We call the $x$-exponent of a monomial
its \emph{height}. In degree $ds$, the height and the $Z$-part
$Z^v=\prod_i z_i^{v_i}$ determine the monomial.

Let $2s\le |v|=\sum_i v_i\le3s$. Consider a product of $s$ generators
with $Z$-part $Z^v$. Suppose that $q$ factors are edge generators and
the remaining $t$ have $Z$-degree three. Lemma~\ref{le:gen} shows that
such products suffice even for $K$, which also has generators of higher
$Z$-degree when $D>1$. Since $q+t=s$ and $2q+3t=|v|$, we put
\[
 q=3s-|v|,\qquad t=s-q,\qquad m=ds-|v|=Dq+(D-1)t.
\]
Let $\hyp_\FF(v)$ consist of the vectors $p\in\FF_{\ge0}^{E(G)}$ with
\[
 \sum_e p_e=q,\qquad
 l_i\le u_i:=\sum_{e\ni i}p_e\le v_i,\qquad
 l_i=\begin{cases}
 \max\{0,v_i-t\}&\text{if }I=J,\\
 0&\text{if }I=K.
 \end{cases}
\]
The \emph{load} $u_i$ counts the copies of $z_i$ supplied by the edges.
For $J$, the $t$ squarefree triples supply at most $t$ more, so
$u_i\ge v_i-t$. The edges contribute $h(p)=\sum_e h_ep_e$ to the
height and the triples contribute at most $(D-1)t$. Put
\begin{equation}\label{eq:graphheight}
 \hz_\FF(v)=\{h(p):p\in\hyp_\FF(v)\}+\big([0,(D-1)t]\cap\FF\big).
\end{equation}

\begin{lemma}\label{le:gen}
Let $I=J$ or $K$ and $\FF\in\{\ZZ,\RR\}$. Then $I_{s,\FF}$ is
generated in degree $ds$.
\begin{enumerate}
\item For $2s\le |v|\le3s$, with $v_i\le s$ for all $i$ if $I=J$,
the minimal generators with $Z$-part $Z^v$ are
\[
 x^hy^{m-h}Z^v,\qquad h\in\hz_\FF(v)\cap\ZZ.
\]
Every monomial in $I_{s,\FF}$ with this $Z$-part is divisible by one
of these generators.
\item For the same $v$, if $\hz_\RR(v)$ is nonempty, it is an interval
with both endpoints in $\hz_\ZZ(v)$.
\item For $J$, every minimal generator satisfies $v_i\le s$ for
all $i$, and the largest $Z$-degree of a minimal generator is $3s$.
For $K$ every monomial of degree $ds$ and $Z$-degree at least $3s$
is a minimal generator.
\end{enumerate}
\end{lemma}
\begin{proof}
\emph{Realizing the listed heights.}
Fix $v$ as in the first assertion and $p\in\hyp_\FF(v)$. We first
express $w=v-u$ as a sum of exponent vectors of triples with
nonnegative coefficients in $\FF$ summing to $t$. Since $w\ge0$
and $|w|=3t$, the empty sum suffices for $t=0$.

Suppose $t>0$. For $J$ the triples must be squarefree, and the load
bounds give $0\le w_i\le t$. If $w$ is integral, list the $w_i$ copies
of each $z_i$ consecutively and distribute the list cyclically among
$t$ groups. Each receives three distinct variables. For real $w$
with the same bounds, $w/t$ is a convex combination of incidence
vectors of squarefree triples. Indeed, the polytope $0\le b_i\le1$,
$\sum b_i=3$ has only zero-one vertices, since any nonintegral point
admits opposite perturbations of two fractional coordinates.
For $K$, repetitions are allowed. In the integral case any grouping
into triples works, and in the real case we may give $z_i^3$ weight
$w_i/3$ for each $i$.

The factors in $(x,y)^{D-1}$ attached to the triples supply every
height in $[0,(D-1)t]\cap\FF$. For integral weights, distribute the
desired number of copies of $x$ among the $t$ factors, using at most
$D-1$ in each. For real weights and $D>1$, split each triple's weight
in the same proportion between $x^{D-1}$ and $y^{D-1}$.
By \eqref{eq:newton}, each integer height in \eqref{eq:graphheight}
therefore gives a monomial in $I_{s,\FF}$, minimal by degree.

\smallskip
\noindent\emph{Extreme heights.}
Orient $G$ from the first part to the second with bounds $0,q$.
Add arcs from a source to the first part and from the second to a
sink. The arc at $i$ carries $u_i$ with bounds $l_i,v_i$. This
identifies $\hyp_\RR(v)$ with the polytope of flows of value $q$.
The bounds and supplies are integral, so the polytope is integral
\cite[Chapter~19]{Sch}. If nonempty, its image under $p\mapsto h(p)$
is an interval whose endpoints are attained by integral flows.
Adding $[0,(D-1)t]$ gives the second assertion.

\smallskip
\noindent\emph{Divisibility.}
Let $x^ay^bZ^v\in I_{s,\FF}$. For $J$ we may first replace $v_i$ by
$\min\{v_i,s\}$ for every $i$. This preserves membership by
\eqref{eq:newton}, since each generator of $J$ uses $z_i$ at most
once. Any divisor of the resulting monomial also divides the original
one. We continue to write $v$ for the resulting vector.

By \eqref{eq:newton}, $|v|\ge2s$ and $a+b+|v|\ge ds$. For $|v|\le3s$,
a listed generator $x^hy^{m-h}Z^v$ divides $x^ay^bZ^v$ if and only if
$m-b\le h\le a$. Thus it suffices to show
$\hz_\FF(v)\cap[m-b,a]\ne\varnothing$, since for $\FF=\RR$
both intervals have integral endpoints.

\smallskip
\noindent\emph{The case $I=J$.}
Among the representations in \eqref{eq:newton}, choose one with
minimum total edge multiplicity $q'$. The minimum exists by finiteness
or compactness. The $Z$-degree $3s-q'$ of this representation is at
most $|v|$. We claim that
\[
 q'=\max\{0,3s-|v|\}.
\]
Otherwise $q'>0$ and some vertex $i$ is used with weight less than
$v_i$. If an edge $e$ of positive weight avoids $i$, replace it by
$e\cup\{i\}$. If all edges of positive weight contain $i$, some
triple $\tau$ of positive weight avoids $i$, since $v_i\le s$.
For an edge $e$ of positive weight and $j\in\tau\setminus e$, replace
\[
 (e,\tau)\quad\text{by}\quad
 \big(e\cup\{j\},(\tau\setminus\{j\})\cup\{i\}\big).
\]
Both new triples are squarefree. In either case drop one $x$ or $y$
from the factor attached to $e$. Only the exponent of $z_i$ increases,
so moving one unit of weight for $\ZZ$, or a sufficiently small
positive amount for $\RR$, contradicts minimality.

For $|v|\le3s$ we have $q'=q$, so the representation uses all of
$v$. The edge multiplicities then belong to $\hyp_\FF(v)$ and the
height lies in the required intersection. For $|v|>3s$, we have
$q'=0$, so $a+b\ge(D-1)s$. Choose an integral $0\le v'\le v$ with
$|v'|=3s$. Since $v'_i\le v_i\le s$ for every $i$, the construction
above decomposes $v'$ into $s$ squarefree triples. Multiplying these
by a divisor of $x^ay^b$ of degree $(D-1)s$ gives a divisor in $J^s$
of degree $ds$. Products of $s$ triple generators attain $Z$-degree
$3s$.

\smallskip
\noindent\emph{The case $I=K$.}
If $|v|\ge3s$, choose $3s$ variables from $Z^v$ and any $(D-1)s$
remaining variables, counted with multiplicity. Their product lies in
$\n^{3s}\m^{(D-1)s}\subseteq K^s$ and has degree $ds$.
For $|v|=3s$ this gives a listed generator, with $p=0$.
If $|v|<3s$, every representation uses total edge multiplicity at
least $q$, since each other generator has $Z$-degree at least three.
Retaining multiplicity $q$ on the edges, in whole units for $\ZZ$,
gives $p\in\hyp_\FF(v)$ with
\[
 a-h(p)\ge0,\qquad b-Dq+h(p)\ge0.
\]
These differences sum to at least $(D-1)t$, since
$a+b\ge ds-|v|=Dq+(D-1)t$. Hence $[h(p),h(p)+(D-1)t]$ meets
$[m-b,a]$, and in the integral case their intersection contains
an integer.
\end{proof}

\section{Regularity and normalization for labeled bipartite graphs}\label{sec:graph}

Consecutive elements $a<b$ of a finite set of integers form a
\emph{gap} of length $b-a$ if $b-a\ge2$. By Lemma~\ref{le:gen},
integral closure fills all gaps in $\hz_\ZZ(v)$. We bound their
lengths by joining integral flows on opposite sides of each gap.
For fixed loads we use chordless cycles, as in the description of
the defining ideal of a bipartite edge ring
\cite[Theorem~3.2]{Katzman}. Varying the loads requires exchanges
along paths.

\begin{lemma}\label{le:gaps}
Let $2s\le |v|\le3s$, with $v_i\le s$ for all $i$ if $I=J$.
Any two points of $\hyp_\ZZ(v)$ can be joined in $\hyp_\ZZ(v)$
by alternating unit flips on induced cycles of length at most $2q$
and, if $t>0$, by exchanges of one edge unit for another.
Consecutive elements of $\hz_\ZZ(v)$ differ by at most $L_s$.
\end{lemma}
\begin{proof}
Regard $p,p'\in\hyp_\ZZ(v)$ as flows in the network of
Lemma~\ref{le:gen}. Both have value $q$, so $p'-p$ has zero net flow
at every vertex, including the source and sink. Reverse the arcs
with negative difference and use the absolute differences as
multiplicities. The resulting circulation decomposes into simple
directed cycles. Write $\gamma_1,\ldots,\gamma_N$ for their signed
unit changes in the original orientation. Since all changes on
each arc have the same sign, for every $A\subseteq\{1,\ldots,N\}$
we have
\[
 p'=p+\sum_{j=1}^N\gamma_j,\qquad
 \min(p,p')\le p+\sum_{j\in A}\gamma_j\le\max(p,p').
\]
We may therefore apply the cycles in any order.

\smallskip
\noindent\emph{Cycles avoiding the source and sink.}
Alternately adding and subtracting one preserves all loads. The
length is at most $2q$, since each edge to be decreased carries a
unit. A chord splits the cycle into two odd paths. First flip along
the path beginning and ending with decreases, adding one to the chord.
Then flip along the other path, subtracting one from the chord.
Both flips preserve loads, nonnegativity and total edge multiplicity
$q$. Induction reduces the move to flips on induced cycles, each
changing the flow height by at most $L_s$.

\smallskip
\noindent\emph{Cycles involving the source or sink.}
Here $t>0$, since $t=0$ forces $u_i=v_i$ for all $i$. Remove the
source and sink from the cycle. If it contains just one of them,
an even path remains. If it contains both, two vertex-disjoint odd
paths remain. The signs alternate along each path.

Each exchange pairs an increase with a decrease, preserving $q$.
In the case of two odd paths, one begins and ends with increases
and the other begins and ends with decreases, since the full cycle
preserves $q$. Pair an end edge of one path with an end edge of
the other. On the remaining even paths, or on the single even path,
pair consecutive edges.

The exchanges must also respect the load bounds. Make a graph on the
exchanges by joining two that meet at an internal vertex of a path.
This graph is a path, since in the case of two odd paths the exchange
between their end edges joins the two lists. At a shared vertex $i$,
let $E_i^+,E_i^-$ denote the exchanges increasing and decreasing its
load. For the load $u_i$ before the cycle, require
\[
 u_i=v_i\ \Longrightarrow\ E_i^-\prec E_i^+,\qquad
 u_i=l_i\ \Longrightarrow\ E_i^+\prec E_i^-.
\]
The edge to be decreased carries a unit, so $v_i\ge u_i\ge1$.
Since $t>0$, we have $l_i<v_i$. The requirements orient a subset of
the edges of a path and hence admit a common ordering. At an endpoint
the sole change agrees with the full cycle. A vertex internal to a
pair retains its load. Each exchange is therefore feasible and changes
the flow height by at most $D$.

\smallskip
\noindent\emph{The gap bound.}
If $\hyp_\ZZ(v)$ is nonempty, a chain from a minimizer to a maximizer
of $h(p)$ crosses every gap in the flow heights. For $t=0$ only flips
occur, giving the bound. For $t>0$ consecutive flow heights differ by
at most $\max\{D,L_s\}$. Adding $\ints{0}{(D-1)t}$ to each height
bounds the difference between consecutive elements of $\hz_\ZZ(v)$ by
\[
 \max\{1,\max\{D,L_s\}-(D-1)t\}\le L_s. \qedhere
\]
\end{proof}

\begin{theorem}\label{thm:graph}
For $I=J$ or $K$ and every $s\ge1$,
\[
 \reg I^s=ds+L_s-1,\qquad \reg\cl{I^s}=ds.
\]
The ideal $\cl{I^s}$ has linear quotients. Moreover,
\[
 I^s=\cl{I^s}\quad\Longleftrightarrow\quad L_s=1
 \quad\Longleftrightarrow\quad I^s\text{ has a linear resolution}.
\]
In this case $I^s$ has linear quotients. If $L_s>1$, then $I^s$ has
a minimal first syzygy of degree $ds+L_s$.
\end{theorem}
\begin{proof}
Let $B=I^s$ or $\cl{I^s}$. Our block order on $G(B)$ is similar to
Conca's \cite[proof of Lemma~4.3]{Conca}. The only nonlinear minimal
colon generators are powers $x^\ell$ arising from gaps of length $\ell$.
Start with generators of $Z$-degree at least
$3s$, in decreasing lexicographic order for $z_1>\cdots>z_n>x>y$.
If $w$ precedes $g$ here, let $\xi$ be the first variable where their
exponents differ. Some later variable $\eta$ has larger exponent in
$g$. For $J$ and $\xi\in Z$ we may take $\eta\in Z$ since both
$Z$-degrees are $3s$. By Lemma~\ref{le:gen}, $\xi g/\eta$ is an
earlier generator, and $\xi\mid w/\gcd(w,g)$. This part of the
order gives linear quotients.

Group the rest by their $Z$-parts $Z^v$ in decreasing order of $|v|$,
breaking ties arbitrarily. Within each group use decreasing height.
For $g=x^h y^{m-h}Z^v$ let $h'$ be the next larger height in its
group, if one exists. We claim that
\[
 B_{<g}:g=(z_i\mid i\in A_v)+(x^{h'-h}),\qquad
 A_v=\begin{cases}
 \{i:v_i<s\}&\text{if }I=J,\\
 \{1,\ldots,n\}&\text{if }I=K,
 \end{cases}
\]
omitting the last summand if $h'$ does not exist. Indeed, for
$i\in A_v$ we have $|v+e_i|\le3s$, where $e_i$ is the $i$th unit
vector. For $J$ we also have $v_i+1\le s$. By Lemma~\ref{le:gen},
$z_i g$ has a divisor in $G(B)$ with $Z$-part $Z^{v+e_i}$.
Its larger $Z$-degree puts it before $g$, so $z_i\in B_{<g}:g$.
Conversely, every predecessor outside the group has larger exponent
in some such coordinate. Within the group, height $k>h$ contributes
$x^{k-h}$.

When $h'$ exists, $h'-h=1$ for $\cl{I^s}$ by Lemma~\ref{le:gen}
and $h'-h\le L_s$ for $I^s$ by Lemma~\ref{le:gaps}. Thus $\cl{I^s}$
has linear quotients and regularity $ds$, while \eqref{eq:colon}
gives $\reg I^s\le ds+L_s-1$. If $L_s=1$, every integer height
between the endpoints occurs, so $I^s=\cl{I^s}$ by Lemma~\ref{le:gen}.

For equality when $L_s>1$, choose an induced cycle $C$ of length
$2r\le2s$ with $\Delta(C)=L_s$. Repeating a single edge $e$ of $C$
preserves the gap. More precisely, put
\[
 v=\ind_{V(C)}+(s-r)\ind_e.
\]
Only edges of $C$ can occur, since $|v|=2s$ and $C$ is induced.
At a vertex of $C$ outside $e$ the load is one. Choosing either
incident edge determines all multiplicities around $C$. Adding
$s-r$ copies of $e$ to each perfect matching realizes both choices.
The generators $g_1,g_2$ differ in height by $L_s$.

Any minimal generator of $I^s$ dividing $w=\operatorname{lcm}(g_1,g_2)$
has $Z$-degree at least $2s$, hence $Z$-part $Z^v$. Only $g_1,g_2$
divide $w$, giving one relation in multidegree $w$ and none in any
proper divisor. This minimal first syzygy has degree $ds+L_s$,
proving equality and the equivalences.
\end{proof}

\begin{proof}[Proof of Theorem~\ref{thm:conca}]
Take $D=1$ and label the odd edges of the $2T$-cycle by one and
the even edges by zero. Its only induced cycle has discrepancy $T$, so
$L_s=1+(T-1)\ind_{\{s\ge T\}}$. The assertions follow from
Theorem~\ref{thm:graph}. In particular, neither $J_T^s$ nor $K_T^s$
is linearly presented for $s\ge T$.
\end{proof}

We now identify the missing heights that give new generators of the
normalization. Write $F_s=\cl{I^s}$ and $F_0=S$. For each induced
cycle $C$, let $r_C=|C|/2$, $Z_C=\prod_{z_i\in V(C)}z_i$ and let
$a_C\le b_C$ be the weights of its perfect matchings. Then
$b_C-a_C=\Delta(C)$. Put
\[
 u_{C,j}=x^jy^{Dr_C-j}Z_C,\qquad
 Q_C=(u_{C,j}\mid a_C<j<b_C,\ j\in\ZZ).
\]
We count each induced cycle once. If $\Delta(C)\le1$, then $Q_C=0$.

\begin{theorem}\label{thm:normalization}
For $I=J$ or $K$ and every $s\ge1$,
\begin{equation}\label{eq:normalized-powers}
 F_s=I^s+\sum_{r_C\le s} Q_C I^{s-r_C}.
\end{equation}
A minimal set of monomial generators of $\cl{\mathcal R(I)}$ as
an $\mathcal R(I)$-module is
\[
 1,\qquad u_{C,j}U^{r_C}\quad(a_C<j<b_C).
\]
Replacing $1$ by the monomials $gU$ for $g\in G(I)$ gives a minimal
set of $S$-algebra generators. Here $\deg x=\deg y=\deg z_i=(1,0)$
and $\deg U=(0,1)$.
\end{theorem}
\begin{proof}
The endpoints $u_{C,a_C},u_{C,b_C}$ are products of $r_C$ edge
generators. For each integer $j$ with $a_C<j<b_C$ we have
\[
 u_{C,j}^{\Delta(C)}
 =u_{C,a_C}^{\,b_C-j}u_{C,b_C}^{\,j-a_C}
 \in (I^{r_C})^{\Delta(C)}.
\]
Hence $Q_C\subseteq F_{r_C}$, proving one inclusion in
\eqref{eq:normalized-powers}.

Conversely, let $x^\lambda y^{m-\lambda}Z^v\in G(F_s)\setminus I^s$.
By Lemma~\ref{le:gen}, $2s\le |v|<3s$. Put $k_0=(D-1)t$.
Each $p\in\hyp_\ZZ(v)$ supplies the whole interval
$\ints{h(p)}{h(p)+k_0}$ of heights in $I^s$. This interval lies
strictly below or strictly above $\lambda$. Both possibilities occur
since $\lambda\in\hz_\RR(v)$ and the endpoints of $\hz_\RR(v)$
belong to $\hz_\ZZ(v)$.

Join a flow of the first type to one of the second by
Lemma~\ref{le:gaps}. The flow heights $h_-,h_+$ immediately before
and after the first crossing satisfy
\[
 h_-+k_0<\lambda<h_+,\qquad h_+-h_-\ge k_0+2.
\]
An exchange requires $t\ge1$ and changes the flow height by at most
$D\le k_0+1$. The crossing must therefore replace the matching of
weight $a_C$ by that of weight $b_C$ on a single induced cycle $C$.

We can keep all other factors fixed. Removing the matchings leaves
the same $q-r_C$ edges with multiplicities. Since the flip preserves
the loads $u$, we use the same $t$ triples for $v-u$, attaching
$y^{D-1}$ to each to keep its height zero. With the common edges
they give $w\in I^{s-r_C}$ of height $h_--a_C$. Since
$h_+-h_-=b_C-a_C$, we get
\[
 a_C<j:=\lambda-h_-+a_C<b_C,\qquad
 x^\lambda y^{m-\lambda}Z^v=w u_{C,j},
\]
by comparing $Z$-parts, heights and total degrees. This proves
\eqref{eq:normalized-powers} and both generation assertions.

For minimality, a product of $r_C$ generators of $I$ dividing
$u_{C,j}$ could use only edges, since $|V(C)|=2r_C$. These would
form a perfect matching of $C$, forcing $j=a_C$ or $b_C$. Also
$Z_{C'}\mid Z_C$ for an induced cycle $C'$ forces $C'=C$, since
every proper induced subgraph of $C$ is a forest. Thus no interior
monomial is a product of others, even with coefficients in
$\mathcal R(I)$. The $gU$ are indispensable in $U$-degree one.
\end{proof}

For an edge ideal $B$, the additional algebra generators correspond
to pairs of vertex-disjoint induced odd cycles with no edge between
them \cite[Theorem~6.9]{VV}. In $\cl{B^s}/B^s$, remove the summands
from such pairs of total length $2s$ and factor out the images of
multiplication by edges from degree $s-1$. Dupont Garc\'ia
\cite[Theorem~9.1]{DG} shows that the minimal generators of this
quotient correspond to $2j$ pairwise separated induced odd cycles
of total length $2s$, with $j\ge2$.

Laso\'n and Micha{\l}ek \cite[Section~3.1 and Theorem~9]{LM} compute
the Hilbert basis of the cone over $\mathcal P_{k,a}$. The height interval
is $[a,a+1]$ on one edge of a $2k$-cycle and $[0,1]$ on the others.
Here each edge has one label and induced cycles may intersect.

\begin{corollary}\label{cor:normalized-steps}
For $s\ge1$, $F_s\ne IF_{s-1}$ if and only if some induced cycle $C$
has length $2s$ and $\Delta(C)\ge2$. The largest $U$-degree of a
minimal algebra generator is $\max\big(\{1\}\cup\{r_C:\Delta(C)\ge2\}\big)$.
\end{corollary}
\begin{proof}
In \eqref{eq:normalized-powers}, $I^s$ and the terms with $r_C<s$
lie in $IF_{s-1}$. For $r_C=s$ the generators of $Q_C$ are
indispensable by Theorem~\ref{thm:normalization}.
\end{proof}

For $J_T$ the matching weights are $0$ and $T$. Hence
\[
 \cl{J_T^s}=J_T^s+(z_1\cdots z_{2T})xy(x,y)^{T-2}J_T^{s-T}
 \qquad(s\ge T).
\]
All $T-1$ additional generators have $U$-degree $T$.

\begin{example}
For $D=1$, label the odd edges of a six-cycle by one and the even
edges by zero. Adding the chord $\{1,4\}$ labeled zero introduces
a perfect matching $\{\{1,4\},\{2,3\},\{5,6\}\}$ of weight one
between the original weights $0$ and $3$. The two induced four-cycles
have discrepancies $2$ and $1$. Thus the defect changes from
$(0,0,2,2,\ldots)$ to $(0,1,1,1,\ldots)$, and the normalization
now needs just one additional generator, of $U$-degree two.
\end{example}

\subsection*{Prescribing the defect and the number of generators}
By Theorem~\ref{thm:normalization}, each induced cycle $C$ contributes
$c(C)=\max\{0,\Delta(C)-1\}$ module generators in $U$-degree $r_C$.
Together with Theorem~\ref{thm:graph}, this gives Theorem~\ref{thm:intrograph}.
For $s\ge1$ and $r\ge2$ we have
\begin{equation}\label{eq:maxsum}
 f_I(s)=\max\big(\{0\}\cup\{c(C):r_C\le s\}\big),\qquad
 m_I(r)=\sum_{r_C=r} c(C).
\end{equation}

\begin{theorem}\label{thm:profiles}
Fix $D\ge1$. In each family $J,K$ the pairs $(f_I,m_I)$ are
precisely the pairs of nonnegative integer sequences
$(f(s))_{s\ge1},(m(r))_{r\ge2}$ satisfying the following conditions.
\begin{enumerate}
\item $f$ is nondecreasing and eventually constant, $f(1)=0$ and
$f(s)\le Ds-1$ for $s\ge2$.
\item $m$ has finite support. For $r\ge2$,
\[
 f(r)=0\ \Longrightarrow\ m(r)=0,\qquad
 f(r)>f(r-1)\ \Longrightarrow\ m(r)\ge f(r).
\]
\end{enumerate}
Each such pair is realized in both families by the same labeled graph.
\end{theorem}
\begin{proof}
Necessity follows from \eqref{eq:maxsum}, since $\Delta(C)\le Dr_C$
and a strict increase at $r$ requires a cycle of length $2r$
contributing $f(r)$ generators.

Conversely, we first realize the increases in $f$, then adjust $m$
without raising any maximum. Whenever $f(r)>f(r-1)$, label one
perfect matching of a $2r$-cycle by integers in $\ints{0}{D}$ of
sum $f(r)+1\le Dr$ and the other by zeros. This cycle contributes
exactly $f(r)$ of the $m(r)$ generators required in $U$-degree $r$.
For each further generator needed in any degree $r$, use a separate
$2r$-cycle with two edges of one matching labeled one and all others
zero. Its contribution is one, which is at most $f(r)$ since $m(r)>0$.

Take the disjoint union, using the same $x,y$ throughout and triples
on the entire vertex set. The components are the only induced cycles,
so \eqref{eq:maxsum} gives both sequences. If no cycles are needed,
use any forest on at least three vertices.
\end{proof}

A four-cycle labeled alternately one and zero gives $f_I=(0,1,1,\ldots)$.
For any $r\ge3$ we may add arbitrarily many disjoint $2r$-cycles of
discrepancy two. Each increases $m_I(r)$ by one without changing
$f_I$. For this fixed defect sequence the degrees of the new module
generators are therefore unbounded as the graph varies.

\begin{corollary}\label{co:class}
For fixed $D\ge1$ either family realizes exactly the nondecreasing,
eventually constant integer sequences $f$ with
\[
 f(1)=0,\qquad 0\le f(s)\le Ds-1\quad(s\ge2).
\]
The normal defect is zero. For $D=1$ each such sequence has a
squarefree cubic realization and a cubic realization with $\dim S/I=2$.

Allowing $D$ to vary, every nondecreasing, eventually constant integer
sequence with $f(1)=0$ occurs for an ideal $K$ with $\dim S/K=2$.
This dimension is minimal if $f\ne0$.
\end{corollary}
\begin{proof}
Apply Theorem~\ref{thm:profiles} with $m(r)=f(r)$ at the strict
increases and $m(r)=0$ elsewhere. The normal defect vanishes by
Theorem~\ref{thm:graph}. If $D$ may vary, take $D=\max\{1,\max_s f(s)\}$.
Then $f(s)\le D\le Ds-1$ for $s\ge2$.

Suppose an ideal $I$ generated in degree $d$ realizes $f$ and
$\dim S/I\le1$. Since $f(1)=0$, we have $\reg I=d$.
By \cite[Theorem~2.5]{CH}, $ds\le\reg I^s\le s\reg I=ds$ for
all $s$, whence $f=0$.
\end{proof}

\begin{corollary}\label{co:n}
Let $d\ge3$, $T\ge2$, $1\le M\le T-1$ and $N\ge d+2T-1$ be integers.
There exists a fully supported squarefree monomial ideal $I$ generated
in degree $d$ in $N$ variables such that, for every $s\ge1$,
\[
 \reg I^s=ds+M\ind_{\{s\ge T\}},\qquad \reg\cl{I^s}=ds.
\]
All $\cl{I^s}$ have linear quotients, as do $I^s$ for $s<T$.
\end{corollary}
\begin{proof}
Take $D=1$. Since $M+1\le T$, we can label $M+1$ odd edges of a
$2T$-cycle by one and all other edges by zero. Add $N-d-2T+1$ isolated
vertices before forming $J$. Both labels occur and the squarefree
triples use every vertex variable. By Theorem~\ref{thm:graph} this
gives the desired defect in degree three. For $I=uJ$, where $u$ is a
product of $d-3$ distinct new variables, we have $I^s=u^sJ^s$ and
$\cl{I^s}=u^s\cl{J^s}$ by translation of the Newton polyhedron.
Multiplication by $u^s$ preserves the colons and increases both
regularities by $(d-3)s$.
\end{proof}

For $T=2$ this recovers the existence result of Ficarra and Moradi
\cite[Theorem~D]{FM} for $\reg I^2=2d+1$. For our ideals we compute
the regularity of every power.

\section{Betti multidegrees and normalization}\label{sec:betti}

In Section~\ref{sec:graph} we used the largest gap to compute $\reg I^s$.
To determine the nonlinear Betti multidegrees, we now consider all gaps.
What happens to the syzygies if we fill some of them?

For a monomial ideal $I$ and $s\ge1$, put $F_s=\cl{I^s}$. Adjoining
any subset of $G(F_s)$ to $I^s$ gives an \emph{intermediate} ideal $H$.
For edge ideals, $\reg I^s=\reg F_s$ for all $s$
\cite[Theorem~1.1]{ChenHu}, \cite[Theorem~1.1]{DMformula}.
Minh and Vu \cite[Theorem~1.1]{MV} proved $\reg H=\reg I^s$ for $s\le4$.
This is sharp. For the graph $E_3$ of Dupont Garc\'ia and Mart\'inez-Bernal
\cite[Theorem~B and Example~5.5]{DM},
$\reg I^5=\reg F_5=11<12=\max_H\reg H$.

For the graphs $E_d$, Dupont Garc\'ia and Mart\'inez-Bernal
\cite[Theorems~5.2 and~5.3]{DM} decompose $H/I^s$ into shifted ideals
in the leaf variables. Dupont Garc\'ia \cite[Theorems~6.1 and~6.2]{DG}
describes the finely graded summands and Betti numbers of discrepancy
modules of edge ideals using least common multiples and relative
Koszul homology.

For $I=J$ or $K$, $\reg H$ takes every integer value from $\reg F_s$
to $\reg I^s$. The remaining gaps determine the nonlinear Betti
multidegrees of $H$. For $H=I^s$ these in turn determine the module
generators of the normalization through $U$-degree $s$.

When $|v|=2s$, every generator in $G(F_s)$ dividing the least common
multiple of two generators with $Z$-part $Z^v$ has the same $Z$-part.
For $|v|>2s$, a proper divisor of $Z^v$ might occur. The following
lemma rules out this possibility whenever there is a gap at $v$.
Recall that $q=3s-|v|$, $t=s-q$ and that the lower bound $l_i$
on the load at $i$ is $\max\{0,v_i-t\}$ for $J$ and zero for $K$.

\begin{lemma}\label{le:minimalgroup}
Suppose $2s\le |v|\le3s$ and, for $I=J$, $v_i\le s$ for all $i$.
If $\hz_\ZZ(v)$ has a gap, no generator in $G(F_s)$ has
$Z$-part properly dividing $Z^v$.
\end{lemma}
\begin{proof}
Suppose that $\hz_\ZZ(v)$ has a gap and that some $g\in G(F_s)$
has $Z$-part $Z^w$ with $w\le v-e_i$, where $e_i$ is the $i$th
unit vector. Since $|w|\ge2s$, we have $|v|>2s$ and $t>0$.
Also $q>0$, since $q=0$ precludes gaps.

By Lemma~\ref{le:gen}, $Z^{v-e_i-w}g$ has a divisor in $G(F_s)$
at $v-e_i$. The same lemma gives an integral flow
$p_0\in\hyp_\ZZ(v-e_i)$ of size $q+1$. Its loads satisfy the bounds
at $v$, with
\[
                  u_k(p_0)>l_k\quad(k\ne i,\ u_k(p_0)>0).
\]
Indeed, for $J$ the lower bound at $v-e_i$ is unchanged at $i$
and equals $\max\{0,v_k-t+1\}$ at $k\ne i$. For $K$ all lower
bounds are zero.

It suffices to join any two flows in $\hyp_\ZZ(v)$ by exchanges alone.
Indeed, by \eqref{eq:graphheight} each flow $p$ contributes the interval
$\ints{h(p)}{h(p)+(D-1)t}$. An exchange changes the height by at most $D$.
Since $t>0$, we have $D\le (D-1)t+1$, so the two intervals overlap
or are adjacent.

We use the extra unit of $p_0$ to make these exchanges. For each
nonnegative integral edge vector $p$ with $u(p)=u(p_0)$ put
\[
 \mathcal D(p)=\{p-\mathbf e_f\in\hyp_\ZZ(v):p_f>0\},
\]
where $\mathbf e_f$ is the unit vector at $f$. We may delete any
unit avoiding $i$. If all meet $i$, then $u_i(p)=q+1>l_i$ since
$\hyp_\ZZ(v)\ne\varnothing$. In either case $\mathcal D(p)$ is
nonempty and any two distinct members differ by one exchange.

Fix $a\in\hyp_\ZZ(v)$. We will join $a$ to $\mathcal D(p_0)$.
Start with $p=p_0$ and cancel common edge units of $p$ and $a$.
Orient the remaining units of $p$ (red) from the part containing
$i$ to the other part and those of $a$ (blue) in reverse.
We first eliminate the directed cycles.
On a simple directed cycle write the red
edges as $L_jR_j$ and the blue ones as $L_{j+1}R_j$, $1\le j\le h$,
where $L_{h+1}=L_1$. With the $L_j$ in the part containing $i$, we may
choose $L_1\ne i$ since $h\ge2$.

Replacing the red units on the cycle by the blue ones gives $p'$.
Both $p$ and $p'$ have size $q+1$. To join $\mathcal D(p)$ to
$\mathcal D(p')$ by flows of size $q$, we delete one unit on $L_1R_1$
and move the deficit from $R_1$ to $R_h$. Set
\[
 p_j=p-\mathbf e_{L_1R_1}
       +\sum_{k=2}^{j}(\mathbf e_{L_kR_{k-1}}-\mathbf e_{L_kR_k}),
       \qquad 1\le j\le h.
\]
The deletions use distinct red edges and
$u(p_j)=u(p)-e_{L_1}-e_{R_j}$. Neither $L_1$ nor $R_j$ is $i$,
so the strict inequalities give $p_j\in\hyp_\ZZ(v)$. These exchanges
join $p_1\in\mathcal D(p)$ to
$p_h=p'-\mathbf e_{L_1R_h}\in\mathcal D(p')$.
Since $u(p')=u(p)$ and $\|p'-a\|_1=\|p-a\|_1-2h$, we can repeat
until no directed cycle remains. We can join successive paths by
at most one exchange in $\mathcal D(p')$.

The red units outnumber the blue units by one. Delete a red unit
avoiding $i$ if possible. If all red units meet $i$, then
$u_i(p)\ge u_i(a)+1>l_i$, so we may delete any of them.
The resulting flow lies in $\mathcal D(p)$, and deletion creates no
directed cycle. In the full network every directed cycle in the
difference with $a$ therefore meets the source or sink.
The path argument of Lemma~\ref{le:gaps} joins this flow to $a$
by exchanges.

Thus every $a\in\hyp_\ZZ(v)$ is joined by exchanges to
$\mathcal D(p_0)$, and any two distinct members of $\mathcal D(p_0)$
differ by one exchange. Hence $\hz_\ZZ(v)$ has no gap, a contradiction.
\end{proof}

For an intermediate ideal $H$, the heights at $v$ form the set
\[
 B_v(H)=\{h\in\ints{0}{ds-|v|}:x^hy^{ds-|v|-h}Z^v\in G(H)\}.
\]
Let $N_j(H)$ count the gaps of length $j\ge2$ in all the sets $B_v(H)$,
and put $g(H)=\max(\{1\}\cup\{j\ge2:N_j(H)>0\})$.

\begin{proposition}\label{prop:intermediate}
For $I=J$ or $K$ and every intermediate ideal $H$, we have
$\n F_s\subseteq I^s$ and
\[
 \dim_k(F_s/H)_{ds+p}=\sum_{j\ge2}N_j(H)\max\{j-1-p,0\}
 \qquad(p\ge0).
\]
Moreover,
\[
 \reg H-ds=\min\{p\ge0:\m^p F_s\subseteq H\}=g(H)-1.
\]
As $H$ varies, $\reg H$ takes every integer value from $ds$ to
$ds+L_s-1$ and no other value.
\end{proposition}
\begin{proof}
By Lemma~\ref{le:gen}, $H$ is generated in degree $ds$ and filling
the gaps in $B_v(I^s)$ gives $B_v(F_s)$. Let
$\Gamma=\{v:B_v(I^s)\text{ has a gap}\}$. Then $2s\le|v|<3s$ for
$v\in\Gamma$. For $J$ we need $v_i<s$ to apply the lemma at $v+e_i$.
Indeed, by Theorem~\ref{thm:normalization} a missing generator at
$v$ is a product of some $u_{C,j}$ and $s-r_C$ generators of $J$,
so $v_i\le1+s-r_C<s$.

Take $g\in G(F_s)$ at $v\in\Gamma$. For each $i$, Lemma~\ref{le:gen}
gives a divisor of $z_i g$ in $G(F_s)$ at $v+e_i$. Since $Z^v$ properly
divides $Z^{v+e_i}$, Lemma~\ref{le:minimalgroup} gives
$v+e_i\notin\Gamma$. Hence the divisor belongs to $I^s$. This proves
$\n F_s\subseteq I^s$, since all missing generators occur in $\Gamma$.

Only multiples of missing generators by monomials in $x,y$
can therefore survive in $F_s/H$. For $v\in\Gamma$,
Lemma~\ref{le:minimalgroup} excludes divisors in $G(F_s)$
from other groups. At $v$, the generators
dividing a monomial of degree $ds+p$ and height $h$ are precisely
those of height in $[h-p,h]$.
Since $B_v(H)$ contains both endpoints of $B_v(F_s)$,
this interval meets $B_v(F_s)$ and misses $B_v(H)$ exactly when
\[
             a+p<h<b\qquad\text{for a gap }(a,b)\text{ in }B_v(H).
\]
A gap of length $j$ contributes $\max\{j-1-p,0\}$ such heights.

If $g(H)=1$, then $H=F_s$ and $\reg H=ds$. Otherwise $M=F_s/H$
has finite length and last nonzero degree $e=ds+g(H)-2$.
Since $M$ is generated in degree $ds$, $\m^pM=0$ if and only if
$ds+p>e$. From $M\subseteq H^0_{\m}(S/H)$ and
$0\to H\to F_s\to M\to0$ we get
\[
 e+1\le\reg(S/H)+1=\reg H\le\max\{\reg F_s,e+1\}=e+1.
\]

For $H=I^s$ this formula and Theorem~\ref{thm:graph} give
$g(I^s)=L_s$. Adjoining generators only
shortens or removes gaps. For $2\le j\le L_s$, leave $j-1$ consecutive
heights missing in one gap of length $L_s$ and fill all others.
Then $g(H)=j$, while $g(F_s)=1$.
\end{proof}

In the order of Theorem~\ref{thm:graph}, each colon is generated by
a regular sequence, so $I^s$ has regular quotients in the sense of
Lu and Zhou \cite{LZ}. The groups of $I^s$ without gaps generate
an ideal $P$ with linear quotients. Passing from $H$ to $H/P$
preserves all nonlinear Betti numbers and gives a direct sum of
shifted ideals in $k[x,y]$.

We record the nonlinear Betti multidegrees in the polynomial
\[
 B_i^{\mathrm{nl}}(H)=\sum_{|\alpha|>ds+i}\beta_{i,\alpha}(H)X^\alpha
 \in\ZZ[X]
\]
and write $e_j(Z)$ for the $j$th elementary symmetric polynomial,
with $e_0(Z)=1$ and $e_j(Z)=0$ for $j>n$.

\begin{theorem}\label{thm:betti}
Let $I=J$ or $K$, $s\ge1$, and let $H$ be intermediate. For $i\ge1$,
\[
 \begin{aligned}
 B_1^{\mathrm{nl}}(H)&=
 \sum_v\ \sum_{\substack{(a,b)\text{ a gap}\\\text{in }B_v(H)}}
 x^b y^{ds-|v|-a} Z^v,\\
 B_i^{\mathrm{nl}}(H)&=e_{i-1}(Z)B_1^{\mathrm{nl}}(H).
 \end{aligned}
\]
In particular,
\[
 \beta_{i,ds+i+j-1}(H)=\binom{n}{i-1}N_j(H)
 \qquad(i\ge1,\ j\ge2).
\]
If $\rho=\min\{s\ge1:I^s\ne F_s\}$ exists, then
$m_I(\rho)=\sum_{j\ge2}(j-1)\beta_{1,d\rho+j}(I^\rho)$.
\end{theorem}
\begin{proof}
Let $\Gamma=\{v:B_v(I^s)\text{ has a gap}\}$. The groups outside
$\Gamma$ are unchanged in $H$ and generate $P$. They retain linear
quotients in the order of Theorem~\ref{thm:graph}. Indeed, all groups
with $|v|\ge3s$ remain. For $|v|<3s$, each group at $v+e_k$
needed for the colon lies outside $\Gamma$ by
Lemma~\ref{le:minimalgroup}. Hence $P$ has a $ds$-linear resolution.
From $0\to P\to H\to H/P\to0$ we obtain
\[
 \Tor_i^S(k,H)_\alpha\cong\Tor_i^S(k,H/P)_\alpha
 \qquad(|\alpha|>ds+i),
\]
since both adjacent Tor groups of $P$ vanish in these multidegrees.

For $v\in\Gamma$ put $m_v=ds-|v|$ and
$L_v=(x^ay^{m_v-a}:a\in B_v(H))\subseteq k[x,y]$.
The maps $f\mapsto Z^vf+P$ on $L_v$ give a multigraded $S$-isomorphism
\[
             \bigoplus_{v\in\Gamma} Z^v L_v \ \cong\ H/P,
\]
where $Z^v$ denotes the shift and each $z_i$ acts by zero on the left.
Indeed, for each generator $g$ at $v\in\Gamma$, the divisor of $z_i g$
at $v+e_i$ found in Proposition~\ref{prop:intermediate} belongs to $P$.
The maps are therefore $S$-linear, and their images generate $H/P$.
Lemma~\ref{le:minimalgroup} excludes monomials of $P$ from $Z^vL_v$,
and distinct $v$ give disjoint monomial bases. This proves injectivity.

For $a\in B_v(H)$ let $E_a$ be the basis vector for $f_a=x^ay^{m_v-a}$.
The first syzygy module of $L_v$ is free on
\[
             x^{b-a}E_a-y^{b-a}E_b
             \qquad(a<b\text{ consecutive in }B_v(H)).
\]
Indeed, for any monomial $u$ the indices with $f_a\mid u$ form a
consecutive block. Successive differences of the vectors $(u/f_a)E_a$
form a $k$-basis of the relations in multidegree $u$ and are precisely
the multiples of these syzygies in that degree.

Since each $z_i$ acts by zero, we tensor this resolution over $k$
with the Koszul resolution of $k$ over $k[Z]$ and shift by $Z^v$.
The resulting $S$-resolution is minimal. In homological degree $i$
the nonlinear terms have precisely the multidegrees
\[
 x^by^{m_v-a}Z^v\prod_{z\in A}z,\qquad
 (a,b)\text{ a gap in }B_v(H),\quad A\subseteq Z,\quad |A|=i-1.
\]
Each gap of length $j$ thus contributes $\binom{n}{i-1}$ terms
of degree $ds+i+j-1$.

By Proposition~\ref{prop:intermediate},
\[
 \sum_{j\ge2}(j-1)\beta_{1,ds+j}(I^s)=\dim_k(F_s/I^s)_{ds}.
\]
At $s=\rho$ we have $IF_{\rho-1}=I^\rho$, so the right-hand side counts
exactly the new module generators by Theorem~\ref{thm:normalization}.
\end{proof}

For $s>\rho$ the sum may count multiples of earlier generators.
For instance, it is positive for $J_T^s$ when $s>T$, although
$m_{J_T}(s)=0$.

\subsection*{Recovery from Betti multidegrees}
The sum above counts missing heights without recording the $Z$-parts
at which they occur.
To recover the module generators through $U$-degree $s$, we retain
the nonlinear Betti multidegrees of $I^s$ of least possible $Z$-degree.
In $Z$-degree $2s$ only edges occur, and repeating an edge of an induced
cycle preserves any gap between its matching weights.
Since $e_{i-1}(Z)$ adds $i-1$ to the $Z$-degree, we set
\[
 \Pi_i=\conv\{\alpha:\beta_{i,\alpha}(I^s)>0,\quad
                      |\alpha|>ds+i,\quad |\alpha_Z|=2s+i-1\},
\]
where $\alpha=(\alpha_x,\alpha_y,\alpha_Z)$ and $\conv\varnothing=\varnothing$.
For $W\subseteq Z$, consider the coordinate face
$\Pi(W)=\{\alpha\in\Pi_1:\alpha_z=0\text{ for }z\in Z\setminus W\}$.
Let $\mathcal W_s$ consist of the inclusion-minimal $W$ with
$\Pi(W)\ne\varnothing$.

\begin{theorem}\label{thm:recover}
Let $I=J$ or $K$, $s\ge1$ and $1\le i\le n+1$. Suppose that the
generating degree $d$, the ordered pair $(x,y)$ and the vertex
variables $Z$ are known. Then $\Pi_i$ determines all minimal monomial
$\mathcal R(I)$-module generators of $\cl{\mathcal R(I)}$ of
$U$-degree at most $s$. It determines the entire set of generators
if $s\ge\lfloor n/2\rfloor$. For every $n\ge4$ and $d\ge3$ this bound
is sharp in both families, even for connected graphs.

The sets in $\mathcal W_s$ are precisely the vertex sets of the
induced cycles $C$ with $r_C\le s$ and $\Delta(C)\ge2$.
For $W\in\mathcal W_s$, let $C=G[W]$, put $r=|W|/2$ and let
$\bar\alpha$ be the arithmetic mean of the vertices of $\Pi(W)$. Then
\[
 b_C-a_C=|\bar\alpha|-ds,\qquad
 a_C+b_C=\frac rs(Ds+\bar\alpha_x-\bar\alpha_y).
\]
If $r<s$, the face $\Pi(W)$ is a $(2r-1)$-simplex and determines
the edges of $C$ and their labels.
\end{theorem}
\begin{proof}
\emph{Recovering $\Pi_1$.}
All coefficients in Theorem~\ref{thm:betti} are nonnegative, so
taking convex hulls in $Z$-degree $2s+i-1$ gives the Minkowski sum
\[
 \Pi_i=\Pi_1+Q_{i-1},\qquad
 Q_{i-1}=\conv\{(0,0,\ind_A):A\subseteq Z,\ |A|=i-1\}.
\]
Here $\ind_A$ is the incidence vector of $A$. Since $Q_{i-1}$ is
nonempty, $\Pi_i=\varnothing$ exactly when $\Pi_1=\varnothing$.
Otherwise the support function
$h_P(u)=\max_{\alpha\in P}\langle u,\alpha\rangle$ satisfies
$h_{\Pi_1}=h_{\Pi_i}-h_{Q_{i-1}}$, which determines $\Pi_1$.

\noindent\emph{Identifying the cycle supports.}
By Theorem~\ref{thm:betti}, $\Pi_1$ is the convex hull of the points
$(b,Ds-a,v)$ for gaps $(a,b)$ in $B_v(I^s)$ with $|v|=2s$.
Since $v\ge0$, $\Pi(W)$ is the convex hull of those points with
$\operatorname{supp}(v)\subseteq W$. For such a gap the first
missing height is $a+1$. Lemma~\ref{le:gen} gives
\[
                 x^{a+1}y^{Ds-a-1}Z^v\in F_s\setminus I^s
\]
and hence $\operatorname{supp}(v)$ contains the vertices of an induced
cycle $C$ with $r_C\le s$ and $\Delta(C)\ge2$ by
Theorem~\ref{thm:normalization}.

Conversely, fix such a cycle $C$ and put $W=V(C)$, $r=r_C$.
As in the proof of Theorem~\ref{thm:graph}, adding $s-r$ copies of
the same edge to both matchings gives a gap with support $W$, so
$\Pi(W)\ne\varnothing$. To recover the matching weights from the
vertices of $\Pi(W)$, we now describe all gaps on this face.

If $|v|=2s$ and $\operatorname{supp}(v)\subseteq W$, only edges
of $C$ can occur at $v$, since $C$ is induced. Write $M_-,M_+$
for the perfect matchings of weights $a_C,b_C$, respectively.
We recall the alternating relation used by Laso\'n and Micha{\l}ek
\cite[Lemma~8]{LM}. Identify edge multisets with their multiplicity
vectors and fix a multiset $p_0$ of $s$ edges of $C$.
For any $p$ with the same loads, the coefficients of $p-p_0$ on
the two edges incident to each vertex sum to zero. Thus they alternate
around $C$, and nonnegativity gives precisely the possibilities
\[
 p=p_0+\ell(M_+-M_-),\qquad
 -\min_{e\in M_+}p_0(e)\le\ell\le\min_{e\in M_-}p_0(e),
 \quad\ell\in\ZZ.
\]
Each step raises the height by $\Delta(C)\ge2$, so consecutive terms
$p_-,p_+$ give a gap. Since the matchings are disjoint,
\[
 R=p_--M_-=p_+-M_+\ge0,\qquad |R|=s-r.
\]
Conversely, for any multiset $R$ of $s-r$ edges of $C$, taking
$p_0=R+M_-$ and $\ell=0,1$ gives consecutive terms and hence a gap
with support $W$.

It follows that $\Pi(W)\ne\varnothing$ exactly when $W$ contains
the vertices of an induced cycle with $r_C\le s$ and $\Delta(C)\ge2$.
As every proper induced subgraph of a cycle is a forest, the minimal
sets $W$ are precisely the asserted vertex sets. If $\Pi_i$ is empty,
$1$ is the only module generator through $U$-degree $s$. This includes
$s=1$ and $n=3$.

\noindent\emph{Recovering the matching weights.}
Fix $W=V(C)\in\mathcal W_s$. We separate the contribution of $C$
from that of the $s-r$ extra edges by setting
\[
             c=(b_C,Dr-a_C,\ind_W),\qquad
             w_e=(h_e,D-h_e,\ind_e)\quad(e\in E(C)).
\]
The heights of $R+M_-$ and $R+M_+$ are $a_C+\sum_e R(e)h_e$
and $b_C+\sum_e R(e)h_e$, respectively. Hence their relation has
Betti multidegree
\[
                       \alpha(R)=c+\sum_e R(e)w_e.
\]
The $w_e$ are linearly independent over $\RR$. In any relation
the $Z$-coordinates force the coefficients to alternate
between $\lambda$ on $M_+$ and $-\lambda$ on $M_-$.
The $x$-coordinate gives $\lambda(b_C-a_C)=0$, whence $\lambda=0$.
In particular, the $\binom{s+r-1}{2r-1}$ multisets give distinct
multidegrees.

Taking convex hulls, we obtain
\[
                  \Pi(W)=c+(s-r)\conv\{w_e:e\in E(C)\}.
\]
For $r=s$ this is the point $c$. For $r<s$, $(\alpha(R)-c)/(s-r)$
is an average of the $w_e$, attaining $w_e$ for $s-r$ copies of $e$.
Independence gives a simplex with vertices $c+(s-r)w_e$. Averaging
over the vertices gives equal weight to each edge. Since
$\sum_{e\in E(C)}h_e=a_C+b_C$, in both cases
\[
 \bar\alpha_x=b_C+\frac{s-r}{2r}(a_C+b_C),\qquad
 \bar\alpha_y=Ds-a_C-\frac{s-r}{2r}(a_C+b_C).
\]
Adding and subtracting, with $|\bar\alpha_Z|=2s$, gives the two
formulas. If $r<s$, the two $Z$-coordinates exceeding one at
a vertex $\alpha$ identify $e$, and $h_e=(\alpha_x-b_C)/(s-r)$.

For each $W$ we now know $r,a_C,b_C$ and hence the generators
$x^jy^{Dr-j}Z_CU^r$ with $a_C<j<b_C$. By
Theorem~\ref{thm:normalization}, these and $1$ exhaust the list
through $U$-degree $s$. It is complete for $s\ge\lfloor n/2\rfloor$
since $2r_C\le n$.

\noindent\emph{Sharpness.}
Let $n\ge4$, $d\ge3$ and $T=\lfloor n/2\rfloor$.
Take a $2T$-cycle $C$, attaching a leaf by
an edge labeled zero if $n$ is odd. Label one cycle edge by one and
the rest by zero, or alternate one and zero. The matching weights
are $(0,1)$ and $(0,T)$, respectively. In both cases $\Pi_i$ is empty
for $s<T$ by Theorem~\ref{thm:graph}. Only the second labeling gives
additional generators $x^jy^{DT-j}Z_CU^T$, $1\le j<T$. This proves
sharpness and completes the proof of Theorem~\ref{thm:introrecover}
as well.
\end{proof}

The condition $r<s$ is necessary in general for recovering the labels.
For $G=C_4$ on $W=Z$ with alternating labels zero and one, $D=1$ and
$s=2$, we have $\Pi_1=\Pi(W)=\{(2,2,\ind_W)\}$. Interchanging zero
and one leaves $\Pi_1$, and hence every $\Pi_i$, unchanged.

\subsection*{Cycles and examples}
For $J_T$ and $K_T$ the proof of Theorem~\ref{thm:recover}
counts the gaps at $|v|=2s$. A gap can persist at $|v|>2s$.
Consider $J_3$ with $s=4$ and
$v=(2,1,2,1,2,1)$, so $q=3$ and $t=1$. Each odd vertex carries
at least one unit and each even vertex at most one. The loads on
each side sum to three, forcing all loads to be one. The remaining
triple is $z_1z_3z_5$. With $E_j=z_jz_{j+1}$ and $z_7=z_1$,
the two possible products are
\[
 \begin{aligned}
 (yE_2)(yE_4)(yE_6)\,z_1z_3z_5&=y^3Z^v,\\
 (xE_1)(xE_3)(xE_5)\,z_1z_3z_5&=x^3Z^v.
 \end{aligned}
\]
Thus $\hz_\ZZ(v)=\{0,3\}$. Among the ideals $J_T,K_T$, only
$J_3$ admits a gap when triples occur.

\begin{corollary}\label{cor:conca-betti}
For Conca's ideal $J_T$ and all $s\ge T\ge2$, $i\ge1$,
\[
 \beta_{i,3s+i+T-1}(J_T^s)=\binom{2T}{i-1}
 \left[\binom{s+T-1}{2T-1}
          +2\,\ind_{\{T=3\}}\binom{s+2}{6}\right].
\]
All other nonlinear graded Betti numbers vanish. The same assertions
hold for $K_T$ with the second summand omitted.
\end{corollary}
\begin{proof}
Write $M_0,M_1$ for the matchings labeled zero and one, respectively.
Given a gap $(a,b)$ at $v$, join flows of heights $a,b$ as in
Lemma~\ref{le:gaps}. The first step above $a$ reaches at least $b$.
As $D=1$, an exchange changes the height by at most one, so this
step flips $M_0$ to $M_1$. In particular $q\ge T$ and all loads $u_i$,
unchanged by the flip, are positive.

Suppose $t>0$. We examine the load bounds that prevent us from
realizing the flip by exchanges.
At each vertex on one side, pair the deletion of its $M_0$-edge with
the addition of its $M_1$-edge. This fixes the loads on that side.
On the other side the $T$ exchanges transfer one unit at a time
around a directed cycle. At an upper bound the outgoing
transfer must precede the incoming one, and at a lower bound the
reverse holds. These restrictions suffice since $l_i<v_i$ and each
deleted edge carries a unit and is used only once.

The restrictions orient a subset of the edges of a cycle on the
$T$ transfers, with two parallel edges for $T=2$. A directed cycle
requires all loads on the latter side to be at their upper bounds
or all at their lower bounds. Otherwise a topological ordering realizes
the flip by exchanges, each raising the height by one. Since the flip
starts at height at most $a$ and ends at height at least $b$, we
would attain the forbidden height $a+1$.

Interchanging the two sides, we see that on each side all loads
are at their upper bounds or all are at their lower bounds.
Let $c$ count the sides at their lower bounds. Since $u_i>0$, only
$J_T$ permits equality at a lower bound, in which case $v_i-u_i=t$.
The triples use each vertex on these $c$ sides $t$ times and no
other vertex. Consequently
\[
 3t=\sum_i(v_i-u_i)=
 \begin{cases}
  0 &\text{for }K_T,\\
  cTt &\text{for }J_T.
 \end{cases}
\]
Since $T\ge2$ and $t>0$, only $J_3$ with $c=1$ is possible.

For $t=0$ we have $u=v$. For $J_3$ with $t>0$ the lower bounds
on one side and the upper bounds on the other each sum to $q$,
again fixing all loads. The argument of Theorem~\ref{thm:recover}
with $q$ edges now identifies each gap with a unique consecutive pair
\[
                R+M_0,\quad R+M_1,\qquad |R|=q-T.
\]
Each gap has length $T$. Conversely, for $t=0$ every such $R$
gives a gap. For $J_3$ and $t>0$, take either side $A$ as a triple
$t$ times. Then
\[
 v_i=1+\deg_R(i)+t\ind_A(i)\le s-T+1,
\]
and the bounds force the indicated loads. The choices of $A$ give
disjoint sets of gaps since $\sum_{i\in A}v_i=q+3t$ and
$\sum_{i\notin A}v_i=q$.

For $t=0$ there are $\binom{s+T-1}{2T-1}$ multisets of $s-T$ edges.
In Laso\'n and Micha{\l}ek \cite[Theorem~12 and Claim~13]{LM}, with
$k=T$ and $T\le s\le a-2$, each such multiset indexes $a-s-1$ missing
lattice points. Here, for every $s\ge T$, it gives one gap of length
$T$ and hence one nonlinear first syzygy of degree $3s+T$.
For $J_3$ the additional count is
$2\sum_{t=1}^{s-3}\binom{s-t+2}{5}=2\binom{s+2}{6}$.
Theorem~\ref{thm:betti} now gives the result.
\end{proof}

For $T=s=2$, Corollary~\ref{cor:conca-betti} recovers the nonlinear strand $(1,4,6,4,1)$ in
\cite[Example~1.4]{Wh} and \cite[proof of Theorem~1]{SY}.
Kumar and Kumar \cite[Example~1.2]{KK} computed $\reg J_2^2=7$
and $\reg\cl{J_2^2}=6$. Farrokhi D.G., Sadegh and
Yazdan Pour \cite[Theorem~3.3]{FSY} characterize the linearly presented
squarefree cubic ideals whose squares fail to be linearly presented.

\begin{remark}
The two triples given by the bipartition classes of the six-cycle
raise the degree of the polynomial counting nonlinear first syzygies
from five for $K_3$ to six for $J_3$. The ideals have the same pair $(f_I,m_I)$
and the same additional module generators
$xy^2Z_CU^3$ and $x^2yZ_CU^3$ over their respective Rees algebras.
\end{remark}

\begin{example}\label{ex:graded}
The nonlinear graded Betti numbers of one power need not determine
the number of minimal module generators in each $U$-degree.
Take $D=1$ and $n=12$. For both ideals $K$ below the only nonlinear
strand of $K^3$ is
\[
          \beta_{i,10+i}(K^3)=12\binom{12}{i-1}\qquad(i\ge1),
\]
yet the pairs $(m_K(2),m_K(3))$ are $(1,0)$ and $(0,12)$.

In the first graph, attach eight leaves by edges labeled zero to
one vertex of a four-cycle $C$ with alternating labels one and zero.
By Theorem~\ref{thm:normalization}, $F_3=K^3+xyZ_C K$.
The twelve missing monomials in degree nine are the multiples of
$xyZ_C$ by the twelve edge generators. Indeed, we have
\[
 xyZ_Cg\notin K^3\quad(g\text{ an edge generator}),\qquad
 xyZ_C\n^3\subseteq K^3.
\]
The $Z$-degree of $xyZ_Cg$ is six, so a factorization in $K^3$
would require three edge factors. If $g$ has height $h$, its edge
together with the matching of weight zero gives the required loads
at height $h$. The leaf loads fix the pendant edge multiplicities.
All multisets with these loads therefore differ by flips on $C$,
and their heights are congruent to $h$ modulo two. This excludes
height $h+1$ for all twelve products.

For a cubic $w$ in $Z$ containing a cycle vertex, use both incident
cycle edges. Otherwise use a leaf edge supplied by $w$ and the edge
labeled one avoiding the attachment vertex. In either case, dividing
$xyZ_Cw$ by the two edge generators leaves a cubic in $Z$.

In the second graph, replace the vertices of a six-cycle by
independent sets and its edges by complete bipartite graphs,
retaining the labels. In cyclic order take
\[
 (\text{set sizes})=(6,2,1,1,1,1),\qquad
 (\text{edge labels})=(1,0,1,0,0,0).
\]
Every four-cycle repeats a set and hence has discrepancy zero.
In an induced cycle of length at least six no two vertices have the
same neighbors on the cycle, so no set can occur twice.
There are therefore $6\cdot2=12$ induced six-cycles, each of
discrepancy two and each contributing one new module generator
in $U$-degree three.

In both cases $L_3=2$, so $N_2(K^3)=\dim_k(F_3/K^3)_9=12$ by
Proposition~\ref{prop:intermediate}. The assertions follow from
Theorem~\ref{thm:betti} and \eqref{eq:maxsum}. The fine grading gives
$\mathcal W_3=\{V(C)\}$ in the first case and twelve six-element
sets in the second.
\end{example}

\begin{example}\label{ex:alltables}
We now fix the number of generators in each $U$-degree.
Even the standard graded Betti tables of all powers need not
determine the minimal monomial $\mathcal R(I)$-module generators
of $\cl{\mathcal R(I)}$. Take $I,I'$ in the family $K$
on the same four-cycle $C$ with $D=3$ and respective labels
$(1,0,1,0)$ and $(2,1,2,1)$ in cyclic order.
The matching weights are $(0,2)$ and $(2,4)$. By
Theorem~\ref{thm:normalization} the only additional generators are
\[
              xy^5Z_CU^2 \quad\text{for }I,\qquad
              x^3y^3Z_CU^2 \quad\text{for }I'.
\]
No permutation of the variables takes one monomial to the other.
Nevertheless, for every $s\ge1$ we have
\[
           \beta_{i,j}(I^s)=\beta_{i,j}((I')^s)\qquad\text{for all }i,j.
\]

For $2s\le |v|\le3s$, adding one to each label leaves the feasible
flows unchanged and raises each height by the flow size $q=3s-|v|$.
By \eqref{eq:graphheight} and
Lemma~\ref{le:gen},
\[
                        B_v((I')^s)=B_v(I^s)+q.
\]
For $|v|>3s$ the groups coincide. Hence the lengths of all gaps agree
and Theorem~\ref{thm:betti} gives equality of the nonlinear graded
Betti numbers.

The linear strands agree as well. For $E=I^s$ or $(I')^s$,
let $A_v(E,p)$ be the set of heights of the monomials in $E$
of degree $5s+p$ with $Z$-part $Z^v$, where $p\ge0$.
For $2s\le |v|\le3s$, Lemma~\ref{le:gen} gives
\[
 A_v(E,p)=B_v(E)+\ints{0}{p},\qquad
 A_v((I')^s,p)=A_v(I^s,p)+q.
\]
Below $Z$-degree $2s$ both sets are empty. Above $3s$ both
ideals contain every such monomial, since they contain
$\n^{3s}\m^{2s}$. The two ideals therefore have the same Hilbert
function. Now
\[
 [t^{5s+i}](1-t)^6\operatorname{Hilb}_E(t)
 =\sum_h(-1)^h\beta_{h,5s+i}(E).
\]
For $h<i$ the terms agree by the nonlinear strands, and for $h>i$
they vanish by the initial degree. This gives equality for $h=i$.

The finely graded first syzygies of the squares distinguish $I$ and $I'$.
By Theorem~\ref{thm:recover} with $r=s=2$, their polytopes $\Pi_1$
are $\{(2,6,\ind_Z)\}$ and $\{(4,4,\ind_Z)\}$, respectively.
\end{example}

\section{Regularity jumps in four variables}\label{sec:four}

On an induced $2r$-cycle the two perfect matchings are the smallest
distinct edge multisets with the same $Z$-part. In Conca's four-variable
construction \cite[Theorem~4.1]{Conca} the analogous relation is
$(z^{r-1}w)^r=(z^r)^{r-1}w^r$. Multiplying $z^r,w^r,z^{r-1}w$
by monomials of degree $D$ in $x,y$ with $x$-exponents $a,b,0$,
respectively, gives two products whose heights differ by $(r-1)a+b$.
For $a=0$ this difference is independent of $r$.

\begin{proposition}\label{prop:four}
Let $r\ge2$, $D\ge1$ and $0\le a,b\le D$ be integers with $a+b>0$.
In $S=k[x,y,z,w]$ set $\m=(x,y,z,w)$ and
\[
 \begin{aligned}
 \fourideal={}&(x^a y^{D-a}z^r,\ x^b y^{D-b}w^r,\ y^Dz^{r-1}w)\\
      &+(z,w)^{r+1}\m^{D-1}.
 \end{aligned}
\]
Put $d=D+r$, $L=(r-1)a+b$ and
\[
 \varepsilon=\begin{cases}
 0 & \text{if }[L/r,L/(r-1)]\cap\ZZ\ne\varnothing,\\
 1 & \text{otherwise}.
 \end{cases}
\]
Then $\dim S/\fourideal=2$ and, for every $s\ge1$,
\[
 \begin{aligned}
 \reg \fourideal^s&=ds+(L-1)\ind_{\{s\ge r\}},\\
 \reg\cl{\fourideal^s}&=\dmax(\cl{\fourideal^s})=ds+\varepsilon.
 \end{aligned}
\]
Moreover, $\cl{\fourideal^s}$ has linear quotients for every $s\ge1$.
\end{proposition}
\begin{proof}
Since $\sqrt{\fourideal}=(z,w)$, we have $\dim S/\fourideal=2$. Fix $s\ge1$ and let
$B=\fourideal^s$ for $\FF=\ZZ$ and $B=\cl{\fourideal^s}$ for $\FF=\RR$.
We group the monomials of $B$ by their $(z,w)$-part. Only the groups
of least $(z,w)$-degree can contribute gaps for $\fourideal^s$ or generators
of degree $ds+1$ for $\cl{\fourideal^s}$.

\smallskip
\noindent\emph{1. Sections in $k[x,y]$.}
For $v=(v_z,v_w)\in\ZZ_{\ge0}^2$ write $Z^v=z^{v_z}w^{v_w}$,
$\nu=v_z+v_w$ and
$\mathfrak b_v=\{u\in k[x,y]\mid uZ^v\in B\}$.
By \eqref{eq:newton}, the least total and $(z,w)$-degrees in $B$ are
$ds$ and $rs$, respectively. Thus $\mathfrak b_v=0$ for $\nu<rs$.
For $\nu\ge(r+1)s$ we have $\mathfrak b_v=(x,y)^{\max\{ds-\nu,0\}}$,
since $(z,w)^{(r+1)s}\m^{(D-1)s}\subseteq \fourideal^s$.

For $\nu=rs+\delta$ with $0\le\delta<s$, the second summand of $\fourideal$
has weight at most $\delta$ in \eqref{eq:newton}. We can thus retain
weight $q=s-\delta$ on the first three generators. Put
$m=ds-\nu=Dq+(D-1)\delta$. Let $\hyp_\FF(v)$ consist of the
triples $(i,j,c)\in\FF_{\ge0}^3$ satisfying
\[
 i+j+c=q,\qquad ri+(r-1)c\le v_z,\qquad rj+c\le v_w.
\]
The corresponding set of heights is
\[
 \hz_\FF(v)=\{ai+bj:(i,j,c)\in\hyp_\FF(v)\}
             +\big([0,(D-1)\delta]\cap\FF\big).
\]
We claim that
\begin{equation}\label{eq:four-section}
 x^\alpha y^\beta\in\mathfrak b_v
 \quad\Longleftrightarrow\quad [m-\beta,\alpha]\cap \hz_\FF(v)\ne\varnothing.
\end{equation}
Indeed, if $x^\alpha y^\beta Z^v\in B$, let $i,j,c$ be the retained
multiplicities in \eqref{eq:newton}, taking whole factors for $\FF=\ZZ$.
For $h_0=ai+bj$, we have $h_0\le\alpha$, $Dq-h_0\le\beta$ and
$m=Dq+(D-1)\delta\le\alpha+\beta$. Thus
$e=\max\{0,m-\beta-h_0\}\in[0,(D-1)\delta]\cap\FF$ satisfies
$m-\beta\le h_0+e\le\alpha$.
Conversely, for such a triple and $e$, the unused $(z,w)$-exponents
sum to $(r+1)\delta$. Together with $(x,y)$-exponents $e,(D-1)\delta-e$
they are realized by weight $\delta$ on $(x,y)^{D-1}(z,w)^{r+1}$.
For integral weights, group the variables into $\delta$ factors.
For real weights, the possible exponent vectors form the product
of two simplices with coordinate sums $(D-1)\delta$ and
$(r+1)\delta$.

For $\FF=\ZZ$ this gives $\mathfrak b_v=(x^h y^{m-h}\mid h\in \hz_\ZZ(v))$.
For $\FF=\RR$ suppose $\mathfrak b_v\ne0$. By convexity $\hz_\RR(v)$
is an interval. If it contains an integer, so does every nonempty intersection in
\eqref{eq:four-section}, since $m-\beta,\alpha$ are integers. Thus
$\mathfrak b_v=(x^h y^{m-h}\mid h\in \hz_\RR(v)\cap\ZZ)$.
Otherwise $\hz_\RR(v)\subset(p,p+1)$ for some $p\in\ZZ$.
Now \eqref{eq:four-section} amounts to
$\alpha\ge p+1$ and $\beta\ge m-p$, so
$\mathfrak b_v=(x^{p+1}y^{m-p})$ is generated in degree $m+1$.

\smallskip
\noindent\emph{2. Sections above the least $(z,w)$-degree.}
Suppose $0<\delta<s$. We show that the integral heights form a
nonempty interval of integers.
An integral triple with $c=0$ exists since
$\lfloor v_z/r\rfloor+\lfloor v_w/r\rfloor\ge\lfloor\nu/r\rfloor-1\ge q$.
From any integral triple with $c>0$ we may pass to
\[
 \begin{cases}
 (i+1,j,c-1)&\text{if }ri+(r-1)c<v_z,\\
 (i,j+1,c-1)&\text{otherwise}.
 \end{cases}
\]
In the second case the unused $w$-exponent is $(r+1)\delta\ge r-1$.
Each move adds $a$ or $b$ to the height. At $c=0$ the feasible
values of $i$ form an integer interval, and a unit step changes
the height by $|a-b|$. Thus all integral triples are connected by
moves that change the height by at most
$\max\{a,b,|a-b|\}\le D\le (D-1)\delta+1$.
Adding $\ints{0}{(D-1)\delta}$ fills every gap. Hence $\hz_\ZZ(v)$
is a nonempty integer interval and $\hz_\RR(v)$ contains an integer.

\smallskip
\noindent\emph{3. Sections of $(z,w)$-degree $rs$.}
When $\delta=0$, both inequalities defining $\hyp_\FF(v)$ are
equalities. In particular $c\equiv v_w\pmod r$ for integral triples.
Starting with an integral triple of largest $c$, if one exists,
the substitution
\[
 (i,j,c)\longmapsto(i+r-1,j+1,c-r)\qquad(c\ge r)
\]
gives all integral triples, raising the height by $L$ at each step.
Two distinct heights therefore require $s\ge r$. For every such $s$,
$v=(r(s-1),r)$ admits exactly two integral triples, $(s-1,1,0)$
and $(s-r,0,r)$.

To describe the real sections, put $t=v_z$. If $t>(r-1)s$,
the triple $c=rs-t$, $i=s-c$, $j=0$ is integral.
For $t\le(r-1)s$ the real triples are given by
\[
 0\le c\le\frac{t}{r-1},\qquad
 i=\frac{t-(r-1)c}{r},\qquad j=s-\frac{t+c}{r}.
\]
Indeed, $t+c\le rs$. Since $L=(r-1)a+b$, we obtain
\[
 ai+bj=bs+\frac{a-b}{r}t-\frac{L}{r}c
      =bs+at-\frac{L}{r}(t+c).
\]
As $c$ varies from $0$ to $t/(r-1)$, this gives
\[
 \hz_\RR(v)=bs+at-t[L/r,L/(r-1)].
\]
If $\varepsilon=0$, this interval contains an integer for every
such $t$. If $\varepsilon=1$, it contains no integer at $t=1$,
for any $s\ge1$.

\smallskip
\noindent\emph{4. Minimal generators and colons.}
For $\nu\le ds$ each nonzero section is generated in degree $ds-\nu$,
except for the principal sections of degree $ds-\nu+1$ at $\nu=rs$.
For $\nu<ds$, increasing either coordinate of $v$ by one strictly
decreases the generating degree of a nonzero section. It follows that
$uZ^v$ is a minimal generator of $B$ for every $u\in G(\mathfrak b_v)$
with $\nu\le ds$. Indeed, after removing a factor $z$ or $w$, the new section is
zero or is generated in degree greater than $\deg u$. Removing
$x$ or $y$ contradicts minimality in $\mathfrak b_v$. These products
exhaust $G(B)$ since $(z,w)^{ds}\subseteq B$.

Order the groups $v$ by decreasing $\nu$ and each group by decreasing
height. At $\nu=ds$ use decreasing $z$-exponent, so each colon after
the first is $(z)$. For $g=uZ^v$ with $\nu<ds$, the colon of the
preceding ideal by $g$ contains $z,w$, since $u$ lies in both sections
obtained by increasing one coordinate. Every predecessor outside the
group contributes a multiple of $z$ or $w$. Within the group the only
possible additional generator is $x^\ell$, where $\ell$ is the
difference to the next larger height. For $\cl{\fourideal^s}$ every such
difference is one, so the ideal has linear quotients. The description
of the sections at $\nu=rs$ now gives
\[
 \reg\cl{\fourideal^s}=\dmax(\cl{\fourideal^s})=ds+\varepsilon.
\]

For $\fourideal^s$, whenever $x^\ell$ occurs, we have $\ell=1$ for $\nu>rs$
and $\ell=L$ for $\nu=rs$. The latter case requires $s\ge r$. The last term of \eqref{eq:colon}
has regularity $ds+\ell-1$ when $x^\ell$ occurs and $ds$ otherwise.
Induction gives the upper bound, attained for $s<r$ by the initial
degree. For $s\ge r$ the two generators at $v=(r(s-1),r)$ have least
common multiple of degree $ds+L$. Any generator dividing it has the
same $(z,w)$-part, since $rs$ is the least $(z,w)$-degree. Their relation
is therefore a minimal first syzygy, which gives the lower bound.
\end{proof}

\begin{corollary}\label{cor:jump}
For any field $k$ and integers $M\ge1$, $r\ge2$, there is a monomial
ideal $\fourideal\subset k[x,y,z,w]$ generated in degree $d=M+r+1$ such that
\[
 \reg \fourideal^s=ds+M\ind_{\{s\ge r\}}\qquad(s\ge1).
\]
Four is the least number of variables in which a homogeneous ideal
generated in one degree can have this defect sequence.
\end{corollary}
\begin{proof}
Taking $a=0$ in Proposition~\ref{prop:four} makes $L=b$ independent
of $r$. Choose $b=D=M+1$.

Let $R$ be a polynomial ring in at most three variables and write a
nonzero homogeneous ideal $B$ as $uB'$, where $u$ is the gcd of its
generators. If $B'=R$, all powers are principal. Otherwise
$\operatorname{ht} B'\ge2$, so $\dim R/B'\le1$. Applying
\cite[Theorem~2.5]{CH} to $B'$ and $(B')^{s-1}$ gives
$\reg (B')^s\le s\reg B'$ by induction. Hence
\[
 \reg B^s=s\deg u+\reg (B')^s\le s\reg B.
\]
If $B$ is generated in degree $e=\reg B$, the initial degree $se$
forces equality for all $s$. For monomial ideals see also
\cite[Theorem~1.1]{DSB}.
\end{proof}

Misra \cite[Theorem~5.1]{Mi} gives a four-variable ideal whose
regularity increases under integral closure. For $r\ge5$, $a=0$ and
$b=D=3$ in Proposition~\ref{prop:four}, we have $L=3$ and
$\varepsilon=1$. The difference $\reg\cl{\fourideal^s}-\reg \fourideal^s$ changes from $1$ to
$-1$ at $s=r$.

\subsection*{The least generating degree}
The construction in Corollary~\ref{cor:jump} gives degree $M+r+1$.
Write $L=M+1=pr+u$ with $0\le u<r$. Within the family of
Proposition~\ref{prop:four} the least generating degree is
\[
 r+\begin{cases}
 \lceil L/r\rceil &\text{if }\varepsilon=0,\\
 p+u               &\text{if }\varepsilon=1.
 \end{cases}
\]
Indeed, $L\le rD$. If $\varepsilon=0$, then
$\lceil L/r\rceil\le L/(r-1)$, so we may take
$a=D=\lceil L/r\rceil$ and $b=L-(r-1)a\in[0,D]$.
If $\varepsilon=1$, then $a\le L/(r-1)$ forces $a\le p$.
Hence $D\ge b\ge p+u$, with equality for $a=p$ and $b=D=p+u$.

For $M=1$ and $r=2$, the choice $D=a=b=1$ gives degree three.
This is optimal among all equigenerated monomial ideals. Indeed,
ideals generated by variables have linear powers, and the same holds
for quadratic monomial ideals with a linear resolution by
\cite[Theorem~3.2]{HHZ}. The cubic ideal just constructed also has normal
integral closure by Corollary~\ref{cor:four-conca}.

\begin{question}
For fixed $M\ge1$ and $r\ge2$, what is the least generating degree
among all equigenerated monomial ideals in $k[x,y,z,w]$ with defect
sequence $M\ind_{\{s\ge r\}}$? Can this minimum always be attained
by an ideal whose integral closure is normal?
\end{question}

\subsection*{Normalization of the Rees algebra}
For $J$ and $K$, a first jump at $r$ forces a new module generator
in $U$-degree $r$. For $\fourideal$, the jump can occur arbitrarily
late, yet all minimal module generators have $U$-degree at most two.

Write $F_s=\cl{\fourideal^s}$ and $F_0=S$. For a monomial ideal $I$ of positive
height and analytic spread $\ell(I)$, the general bound on the
$U$-degrees of minimal $\mathcal R(I)$-module generators of
$\cl{\mathcal R(I)}$ is $\ell(I)-1$ \cite[Corollary~2.6]{PUVV}.
Indeed, localize at the homogeneous maximal ideal and apply Hochster's
theorem \cite[Theorem~1]{Hoch} to the normalization. For equigenerated
$I$ the fiber cone is $k[G(I)]$, so $\ell(I)$ is the rank of the
exponent vectors over $\mathbb Q$. For $\fourideal$ the first three generators
and $y^{D-1}w^{r+1}$ give determinant $dL\ne0$. Thus $\ell(\fourideal)=4$
and the general bound is three.

For a monomial of degree $ds$, fixing the $(z,w)$-degree leaves only
two exponents to specify. This gives a sharper bound. Put
\[
 P=\conv\{(r,a),(0,b),(r-1,0)\},\qquad
 Q=[0,r+1]\times[0,D-1].
\]
These are the convex hulls of the $(z,x)$-exponent pairs of generators
of $\fourideal$ of $(z,w)$-degrees $r$ and $r+1$, respectively.
Write $C_t=\{h\mid(t,h)\in C\}$ for $C\subseteq\RR^2$.
For $\nu=rs+\delta$, $0\le\delta<s$, $q=s-\delta$ and $v=(t,\nu-t)$,
\begin{equation}\label{eq:four-polygon}
 \hz_\RR(v)=(qP+\delta Q)_t.
\end{equation}
Indeed, $(t_0,h_0)=(ri+(r-1)c,ai+bj)$ ranges over $qP$ as
$i,j,c\ge0$ vary with sum $q$. The bounds on $v_z,v_w$ amount to
$0\le t-t_0\le(r+1)\delta$, and the height may increase by any
amount in $[0,(D-1)\delta]$.

\begin{proposition}\label{prop:four-bound}
For $\fourideal$ as in Proposition~\ref{prop:four},
\[
 F_s=\fourideal F_{s-1}\qquad(s\ge3).
\]
Thus $\cl{\mathcal R(\fourideal)}$ is generated as an $\mathcal R(\fourideal)$-module
in $U$-degrees at most two. Moreover, $\cl{\fourideal}$ is normal if and only
if $F_2=F_1^2$.
\end{proposition}
\begin{proof}
Let $s\ge3$ and $g=x^\alpha y^\beta z^t w^{\nu-t}\in F_s$.
If $\nu\ge(r+1)s$, then $g\in(z,w)^{(r+1)s}\m^{(D-1)s}\subseteq \fourideal^s$.
Otherwise write $\nu=rs+\delta$, $q=s-\delta$ and $m=ds-\nu$.
By \eqref{eq:four-section} and \eqref{eq:four-polygon},
$(t,h)\in qP+\delta Q$ for some real $h\in[m-\beta,\alpha]$.
A vertex with coefficient at least one will give a factor of $g$
in $\fourideal$. Keeping the weights $q$ and $\delta$ separate, we apply the
conical form of Carath\'eodory's theorem in $\RR^4$ to write
\[
 (q,\delta,t,h)=
 \sum_{p\in V(P)}\lambda_p(1,0,p)+
 \sum_{u\in V(Q)}\mu_u(0,1,u),
\]
with nonnegative coefficients on the vertex sets $V(P),V(Q)$,
at most four of them positive. If $\delta=0$, at most three
coefficients sum to $s\ge3$. If $\delta>0$ and all coefficients
were less than one, the two positive integer sums $q,\delta$
would require at least $(q+1)+(\delta+1)=s+2>4$ positive terms.
Thus some coefficient is at least one.

The corresponding generator $f$ divides $g$. Indeed, restoring the
other two exponents from the partial degrees gives the weighted sum
$(h,m-h,t,\nu-t)\le(\alpha,\beta,t,\nu-t)$ of exponent vectors.
Subtracting one from the coefficient of $f$ gives a representation
of $g/f$ of weight $s-1$ in \eqref{eq:newton}. Thus
$F_s\subseteq \fourideal F_{s-1}$, and the reverse inclusion is immediate.

Since $\fourideal$ and $F_1$ have the same Newton polyhedron, $\cl{F_1^s}=F_s$.
Hence normality of $F_1$ implies $F_2=F_1^2$. Conversely, this equality
gives by induction
$F_s=\fourideal F_1^{s-1}\subseteq F_1^s\subseteq F_s$ for $s\ge3$.
\end{proof}

\begin{remark}
Hayasaka's theorem also gives a bigraded version of the recurrence
in Proposition~\ref{prop:four-bound}.
Let $A_0$ be generated by the first three monomials of $\fourideal$,
and put $B_0=(x,y)^{D-1}(z,w)^{r+1}$ and $C_{q,\delta}=\cl{A_0^qB_0^\delta}$.
Each monomial in $F_s\setminus\fourideal^s$ has $(z,w)$-degree
$rs+\delta$ with $0\le\delta<s$ and belongs to $C_{s-\delta,\delta}$
by \eqref{eq:four-section} and \eqref{eq:four-polygon}. Since
$A_0,B_0\subseteq\fourideal$, we get
$F_s=\fourideal^s+\sum_{q+\delta=s}C_{q,\delta}$.
The recurrence therefore follows from the bigraded identity
\[
 C_{q,\delta}=A_0C_{q-1,\delta}+B_0C_{q,\delta-1}
 \qquad(q+\delta\ge3),
\]
where terms with negative indices are omitted.

To prove the identity, put $R=S[A_0U_1,B_0U_2]$, $\mathcal M=\cl R$.
By \cite[Theorem~1]{Hoch}, $\mathcal M$ is Cohen--Macaulay, also
over $R$ after localizing $S$ at $\m$. Indeed, modulo the homogeneous
maximal ideal of $R$ the finite normalization is a graded Artinian
$k$-algebra with degree-zero part $k$, hence local.
Since $A_0$ and $B_0$ are nonzero, after localization we have
$\dim R=\dim\mathcal M=\dim S_{\m}+2=6$.
The exponent polytope of $A_0B_0$ projects bijectively onto $P+Q$,
of dimension two since $P$ has area $L/2$. Hence
$s(\mathcal M)=\ell(A_0B_0)=3$ and $\mathbf a(\mathcal M)=(-1,-1)$
by \cite[Corollaries~5.3 and~5.5]{Hay}.

Let $N$ be the $R$-submodule generated by
$\mathcal M_{i,j}=C_{i,j}U_1^iU_2^j$ for $i+j\le2$.
Hayasaka's theorem \cite[Theorem~1.1]{Hay} applies with threshold
$-2+3+1=2$ and $\mathbf a(\mathcal M)+(1,1)=(0,0)$. Since
$\mathcal M/N$ vanishes in total degree two, it vanishes in all
higher degrees, also before localization by homogeneity. Comparing
bidegrees in $\mathcal M=N$ gives the identity.
\end{remark}

We shall see that $F_2=F_1^2$ need only be tested in $(z,w)$-degree
$2r+1$, where factorization amounts to splitting lattice points of $P+Q$.

\begin{theorem}\label{thm:four-normal}
In the notation of Proposition~\ref{prop:four}, $\cl{\fourideal}$ is normal if
$\varepsilon=0$. If $\varepsilon=1$, then $b>a$ and
\[
 \cl{\fourideal}\ \text{is normal}
 \quad\Longleftrightarrow\quad
 (b-a)\left\lceil\frac{r-1}{b}\right\rceil\le r.
\]
\end{theorem}
\begin{proof}
By Proposition~\ref{prop:four-bound}, it suffices to decide whether
every $g\in G(F_2)$ belongs to $F_1^2$. Put $\nu=\deg_{z,w}g$, $t=\deg_z g$.
If $\nu\ge2r+2$, then $g\in \fourideal^2$.

\smallskip
\noindent\emph{The case $\nu=2r$.}
If $\deg g=2d$, then $(t,\deg_x g)$ is a lattice point of $2P$ by
\eqref{eq:four-polygon}. It splits into two lattice points of $P$
\cite[Theorem~16.1]{LN}, giving two degree-$d$ factors in $F_1$.
Otherwise the proof of Proposition~\ref{prop:four} gives
$(2P)_t\subset(p,p+1)$ for some $p\in\ZZ$ and
$g=x^{p+1}y^{2D-p}z^tw^{2r-t}$.

A translate of $P$ by one of its vertices gives a factor in $\fourideal$.
Take $v=(0,b)$ if $t\le r$ and $v=(r,a)$ if $t>r$.
Since $P$ projects onto $[0,r]$,
$\varnothing\ne(v+P)_t\subseteq(2P)_t$. For any $h\in(v+P)_t$,
\[
 (h,2D-h,t,2r-t)\le(p+1,2D-p,t,2r-t).
\]
Subtracting the exponent vector corresponding to $v$ gives a Newton
representation of the quotient in $F_1$. Thus $g\in \fourideal F_1$.

\smallskip
\noindent\emph{The case $\nu=2r+1$.}
Here $\deg g=2d$ and the pairs $(t,\deg_x g)$ run through the
lattice points of $P+Q$. Two factors in $F_1$ must have degree $d$
and $(z,w)$-degrees $r$ and $r+1$, so their pairs lie in $P$ and $Q$,
respectively. Conversely, any such lattice decomposition gives a
factorization. We conclude that $F_2=F_1^2$ if and only if
\[
       (P+Q)\cap\ZZ^2=(P\cap\ZZ^2)+(Q\cap\ZZ^2).
\]
Equivalently, for integers $t,h$ every nonempty intersection
\[
 P\cap\big([t-r-1,t]\times[h-D+1,h]\big)
\]
must contain a lattice point, since the rectangle is $(t,h)-Q$.

For a nonempty intersection, $0\le t\le2r+1$ and $0\le h\le2D-1$.
By integrality the first interval contains $0$ or $r$ and the second
$0$ or $D$. Each thus imposes at most one bound on
$P\subseteq[0,r]\times[0,D]$. Suppose every nonempty vertical section
of $P$ at an integer abscissa contains a lattice point. Cut $P$ by
the first interval. All vertices still have integral abscissas.
If $h<D$, then $h-D+1\le0$. Round the height of a lowest vertex up.
By hypothesis the point stays in its section, and its height is at
most $h$. If $h\ge D$, every point of $P$ has height at most $h$.
Rounding the height of a highest vertex down gives a lattice point
of height at least $h-D+1$. Interchanging coordinates shows that the
analogous condition on horizontal sections also suffices.

For $\varepsilon=0$ the vertical sections have this property by
the proof of Proposition~\ref{prop:four} with $s=1$.
For $\varepsilon=1$, $P_1$ fails this test and $b>a$, since otherwise
$a\in[L/r,L/(r-1)]$. We turn to horizontal sections. At height
$b-1$ the left endpoint is $(r-1)/b$, which leads us to put
$\kappa=\lceil(r-1)/b\rceil$.
Suppose $(b-a)\kappa\le r$. For integer heights $j$ with
$0\le j\le a$ we have $(r-1,j)\in P$, since the upper endpoint
of $P_{r-1}$ is $L/r\ge a$. For $a\le j\le b$ the horizontal section
\[
 \left[\frac{(b-j)(r-1)}{b},\,\frac{(b-j)r}{b-a}\right]
\]
contains $(b-j)\kappa$, since $(r-1)/b\le\kappa\le r/(b-a)$.
Thus every required horizontal section contains a lattice point.

Finally, suppose $\varepsilon=1$ and $(b-a)\kappa>r$.
Since $((r-1)/b,b-1)\in P$ and $0\le\kappa-(r-1)/b<1$, we have
$(\kappa,b-1)\in P+Q$. A decomposition would require a lattice point
of $P$ in $[0,\kappa]\times[0,b-1]$. For integers $0\le u<\kappa$
the lower endpoint of $P_u$ is $b-bu/(r-1)>b-1$.
If $\kappa=1$, then $P_1$ contains no integer by $\varepsilon=1$.
If $\kappa\ge2$, then $b<r-1$ and $\kappa<(r-1)/b+1$, whence
\[
 b-2<b-\frac{b\kappa}{r-1}
 \le b-\frac{(b-a)\kappa}{r}<b-1.
\]
The middle terms are the endpoints of $P_\kappa$, since
$\kappa\le r-1$. This rules out a decomposition and proves that
$x^{b-1}y^{2D-b}z^\kappa w^{2r+1-\kappa}\in F_2\setminus F_1^2$.
\end{proof}

\begin{example}\label{ex:four-bound}
The bound in Proposition~\ref{prop:four-bound} is sharp even for
algebra generators. Take $r=5$, $a=0$ and $b=D=3$. Then
$\varepsilon=1$, $\kappa=2$ and $(b-a)\kappa=6>5$.
Here $P=\conv\{(5,0),(0,3),(4,0)\}$ and $Q=[0,6]\times[0,2]$.
The point $(2,2)=(4/3,2)+(2/3,0)$ lies in $P+Q$. A lattice
decomposition would require a lattice point of $P$ in $[0,2]^2$.
The only vertical sections to check are
\[
 P_0=\{3\},\qquad P_1=[9/4,12/5],\qquad P_2=[3/2,9/5].
\]
None contains an integer in $[0,2]$.
Hence $g=x^2y^3z^2w^9\in F_2\setminus F_1^2$ by the proof of
Theorem~\ref{thm:four-normal}. Membership in $F_2$ also follows from
\[
 g^2=(y^3z^4w)(x^3w^5)(xyw^6)(y^2w^6)\in \fourideal^4.
\]
Since $\deg g=2d$, $gU^2$ is a minimal $S$-algebra generator of
$\cl{\mathcal R(\fourideal)}$.

A product of two elements of $F_1U$ may still be needed as a module
generator. Take $u=xy^2z^3w^2$. Its exponent pair $(3,1)$ is the
centroid of $P$, so $u\in F_1$. If $u^2\in \fourideal F_1$, its degree $2d$ and
$(z,w)$-degree $2r$ would force $(6,2)-v\in P$ for some vertex $v$.
But the barycentric coordinate of $(6,2)-v$ at $v$ is $-1/3$. Thus
\[
 x^2y^4z^6w^4=(xy^2z^3w^2)^2\in F_1^2\setminus \fourideal F_1.
\]
Hence $\fourideal F_1\subsetneq F_1^2\subsetneq F_2$, and $u^2U^2=(uU)^2$
is a minimal $\mathcal R(\fourideal)$-module generator of $\cl{\mathcal R(\fourideal)}$.
\end{example}

\begin{corollary}\label{cor:four-count}
For $\fourideal$ as in Proposition~\ref{prop:four}, let $m_2$ and $a_2$ count
the minimal monomial generators of $\cl{\mathcal R(\fourideal)}$ in $U$-degree
two as an $\mathcal R(\fourideal)$-module and as an $S$-algebra, respectively.
Then
\[
 m_2-a_2=\#\bigl(\operatorname{int}(P)\cap\ZZ^2\bigr),
 \qquad P=\conv\{(r,a),(0,b),(r-1,0)\}.
\]
\end{corollary}
\begin{proof}
The minimal module and algebra generators in $U$-degree two correspond
to $G(F_2)\setminus\fourideal F_1$ and $G(F_2)\setminus F_1^2$,
respectively. Since $\fourideal F_1\subseteq F_1^2$, we have
\[
 m_2-a_2=\#\bigl(G(F_2)\cap(F_1^2\setminus\fourideal F_1)\bigr).
\]

For $g\in G(F_2)$ put $\nu=\deg_{z,w}g$. By the proof of Theorem~\ref{thm:four-normal},
$g\in \fourideal F_1$ if $\nu\ge2r+2$ or if $\nu=2r$ and $\deg g=2d+1$.
For $\nu=2r+1$, any factorization in $F_1^2$ has a factor in $\fourideal$
coming from a lattice point of $Q$. It remains to consider $\nu=2r$ and $\deg g=2d$.

These generators all lie in $F_1^2$ and correspond to lattice points
of $2P$. Write such a point as
$p=\sum_{i=1}^3\lambda_i v_i$, where the $v_i$ are the vertices of $P$,
$\lambda_i\ge0$ and $\sum_i\lambda_i=2$. The monomial belongs to
$\fourideal F_1$ precisely when $p-v_i\in P$ for some $i$, or equivalently
$\max_i\lambda_i\ge1$. The involution $p\mapsto v_1+v_2+v_3-p$
identifies the remaining lattice points with the interior lattice
points of $P$, since the coefficients $1-\lambda_i$ are positive
and sum to one.
\end{proof}

For $D=a=b=1$, Conca \cite[Theorem~4.1]{Conca} proved that
$\fourideal^s$ has linear quotients for $s<r$ and that
$f_{\fourideal}(r)\ge r-1$. Here $L=r$ and $\varepsilon=0$, so
Proposition~\ref{prop:four} gives
\[
 \reg \fourideal^s=(r+1)s+(r-1)\ind_{\{s\ge r\}},\qquad
 \reg\cl{\fourideal^s}=(r+1)s.
\]
For $s\ge r$ the first equality confirms Conca's prediction
\cite[end of Section~4]{Conca}.

\begin{corollary}\label{cor:four-conca}
For $D=a=b=1$, put $\mathfrak q=(z,w)$. Then $\cl{\fourideal}=\fourideal+x\mathfrak q^r$ and
\[
 \cl{\fourideal^s}=\fourideal^{s-1}\cl{\fourideal}=(\cl{\fourideal})^s\qquad(s\ge1).
\]
In particular, $\cl{\fourideal}$ is normal and has linear powers.
The minimal monomial generators of $\cl{\mathcal R(\fourideal)}$ as an
$\mathcal R(\fourideal)$-module are $1$ and $xz^tw^{r-t}U$ for $1\le t<r$.
\end{corollary}
\begin{proof}
Since $\varepsilon=0$, Theorem~\ref{thm:four-normal} gives
$F_s=F_1^s$ and Proposition~\ref{prop:four} gives linear resolutions.
In $(z,w)$-degree $r$ the generators of $F_1$ have exponent pairs
\[
 P\cap\ZZ^2=\{(t,1)\mid t\in\ints{0}{r}\}\cup\{(r-1,0)\},
\]
since $P$ has vertices $(0,1),(r,1),(r-1,0)$. All generators of
$(z,w)$-degree $r+1$ belong to $\fourideal$, so $F_1=\fourideal+x\mathfrak q^r$. As
$x^2\mathfrak q^{2r}=x(z^r,w^r)\cdot x\mathfrak q^r\subseteq \fourideal F_1$, we get
$F_1^2=\fourideal F_1$ and hence $F_s=\fourideal^{s-1}F_1$. The positive-degree module
generators are exactly the $gU$ with $g\in G(F_1)\setminus \fourideal$.
\end{proof}

Conca's four-variable ideal $\fourideal$ and the squarefree cubic
ideal $J_r$ therefore have the same defect sequence. Each requires
$r-1$ additional module generators, in $U$-degree one for
$\fourideal$ by Corollary~\ref{cor:four-conca} and in $U$-degree $r$
for $J_r$ by Theorem~\ref{thm:normalization}.

Let $\fourideal'$ be obtained by deleting $z^{r+1}$ and $w^{r+1}$
from $G(\fourideal)$. Conca \cite[Hint~5.1]{Conca} predicted that
$f_{\fourideal'}(s)=0$ for $s<r$ and $f_{\fourideal'}(r)\ge r-1$.
We show that the deletion preserves the regularity of every power.

\begin{proposition}\label{prop:hint51}
Let $r\ge2$ and $\fourideal'=(xz^r,xw^r,yz^{r-1}w)+zw(z,w)^{r-1}$ in $k[x,y,z,w]$.
Then
\[
             \reg (\fourideal')^s=(r+1)s+(r-1)\ind_{\{s\ge r\}}\qquad(s\ge1).
\]
\end{proposition}
\begin{proof}
We check that the deletion creates no gaps above $(z,w)$-degree $rs$.
For $g\in G((\fourideal')^s)$ put $u=\deg_z g$, $v=\deg_w g$, $c=\deg_y g$
and $\delta=u+v-rs$. Each factor from $zw(z,w)^{r-1}$ contributes
one extra unit of $(z,w)$-degree, so every factorization of $g$ into
$s$ generators of $\fourideal'$ uses exactly $\delta$ such factors. Hence
$g=x^{s-\delta-c}y^cz^uw^v$ with $0\le c\le s-\delta$ and
\[
             u\ge(r-1)c+\delta,\qquad v\ge c+\delta.
\]
For $\delta>0$ these conditions suffice. Fixing $c,\delta$ and
using $i$ copies of $xz^r$ gives precisely
\[
       u\in ri+(r-1)c+\ints{\delta}{r\delta},\qquad 0\le i\le s-\delta-c.
\]
Since $(r-1)\delta\ge r-1$, the intervals cover
$\ints{(r-1)c+\delta}{rs-c}$. For $\delta>0$ the $x$-exponents
at fixed $u,v$ are therefore consecutive.

Order the generators by decreasing $\delta$, breaking ties by
decreasing $u$ and then decreasing height. For $\delta=s$ all colons after
the first are $(z)$. Let $\delta<s$ and $\xi\in\{z,w\}$ with
$\deg_\xi g<rs$. If $c>0$, then $\xi g/y$ satisfies both inequalities
with $(\delta,c)$ replaced by $(\delta+1,c-1)$. If $c=0$, the exponent of the other
variable in $\{z,w\}$ is at least $\delta+1$, so $\xi g/x$ satisfies
them with $(\delta+1,0)$. Either way we obtain an earlier generator,
so $\xi$ belongs to the colon.
Each generator of $\fourideal'$ has both $z$- and $w$-exponents
at most $r$, so $u,v\le rs$. Every predecessor outside the group
$(u,v)$ therefore has a larger exponent in some such $\xi$.

Within the group only $x^\ell$ can contribute, where $\ell$ is the
difference to the next larger height, if any. For $\delta>0$ we have
$\ell=1$. For $\delta=0$ the groups coincide with those in
Proposition~\ref{prop:four} for $D=a=b=1$, so a second height
requires $s\ge r$ and $\ell=r$. This gives the upper bound by \eqref{eq:colon}.

For $s\ge r$ the two generators at $(u,v)=(r(s-1),r)$ are the only
ones dividing their least common multiple, since $rs$ is the least
$(z,w)$-degree. They yield a minimal first syzygy of degree $(r+1)s+r$.
For $s<r$ the initial degree suffices.
\end{proof}

\renewcommand{\bibliofont}{\fontsize{9}{10.5}\selectfont}

\end{document}